\documentclass[11pt]{article}
\usepackage[T1]{fontenc}
\usepackage[utf8]{inputenc}
\usepackage{lmodern}
\usepackage[a4paper,top=1.00in,bottom=1.04in,left=1.07in,right=1.07in]{geometry}
\usepackage{amsmath,amssymb,amsthm,mathtools}
\usepackage{empheq}
\usepackage{microtype}
\usepackage{needspace,tikz,float}
\usepackage{graphicx,subcaption}
\usetikzlibrary{arrows.meta,calc,positioning,decorations.pathreplacing}
\usepackage{xcolor}
\usepackage[hidelinks,bookmarksnumbered=true]{hyperref}
\usepackage{bookmark}
\newcommand{\paperkeywords}{Variational inequalities, finite-type surfaces,
  nonisotropic dilations, local smoothing}
\hypersetup{
  pdfkeywords={\paperkeywords},
  pdftitle={Variational Inequalities for Nonisotropic Averages over Finite-Type Surfaces in R3},
  pdfauthor={Xudong Nie, Dunyan Yan and Yaqing Yang}
}
\allowdisplaybreaks[2]
\numberwithin{equation}{section}
\newtheorem{theorem}{Theorem}[section]
\newtheorem{lemma}{Lemma}[section]
\newtheorem{corollary}[theorem]{Corollary}

\theoremstyle{remark}
\newtheorem{remark}{Remark}[section]
\theoremstyle{plain}
\newcommand{\R}{\mathbb R}
\newcommand{\Z}{\mathbb Z}
\newcommand{\dd}{\,\mathrm d}
\newcommand{\sh}{\mathrm{sh}}
\newcommand{\dy}{\mathrm{dyad}}
\newcommand{\supp}{\operatorname{supp}}
\newcommand{\wh}{\widehat}
\newcommand{\Vsh}{V^{\sh}}
\newcommand{\Vdy}{V^{\dy}}
\newcommand{\tdeltat}{\widetilde\delta_t}
\DeclareMathOperator{\rank}{rank}
\title{Variational Inequalities for Nonisotropic Averages\\
over Finite-Type Surfaces in $\R^3$}
\author{Xudong Nie, Dunyan Yan and Yaqing Yang}
\date{}
\newcommand{\authoraddress}[3]{%
  \par\addvspace{.85\baselineskip}%
  \noindent\begin{minipage}{\linewidth}
    \small\raggedright
    \textsc{#1}\par
    #2\par
    \emph{Email}\enspace\href{mailto:#3}{\texttt{#3}}%
  \end{minipage}\par}
\newcommand{\ucasaddress}{%
  School of Mathematical Sciences, University of Chinese Academy of Sciences,\\
  Beijing 100049, P.R. China}

\newcommand{\Qfull}{Q_{t,j}^{k,\nu}}
\newcommand{\Lfour}{L^4(\R^2\times I,\,\mathrm d y'\,\mathrm d t/t)}

\makeatletter
\renewcommand{\@maketitle}{%
  \begingroup\centering
  {\LARGE\@title\par}%
  \vskip .95em
  {\large\@author\par}%
  \endgroup}
\newcommand{\proofsubsection}[1]{%
  \let\savedproofnumberformat\@seccntformat
  \def\@seccntformat##1{\csname the##1\endcsname.\enspace}%
  \@startsection{subsection}{2}{\z@}%
    {-2.8ex \@plus -0.8ex \@minus -.2ex}%
    {1.4ex \@plus .2ex}%
    {\normalfont\large\itshape}{#1}%
  \let\@seccntformat\savedproofnumberformat}
\makeatother
\begin{document}
\maketitle
\begingroup
\makeatletter
\renewcommand{\@makefntext}[1]{\noindent#1}
\makeatother
\footnotetext[0]{%
  \par
  \noindent This research was supported by the National Key R\&D Program of China
  (Grant No.~2023YFC3007303) and the National Natural Science Foundation of China
  (Grant No.~12271501).}
\endgroup
\begin{abstract}
We prove \(L^p\) bounds for the \(q\)-variation of averages over finite-type
surfaces in \(\R^3\) under nonisotropic dilations.
To treat resonance \((a_3=da_2)\), we establish an \(L^4\) local smoothing
estimate for a class of planar Fourier integral operators that do not
uniformly satisfy the cinematic curvature condition. The loss
\((\delta')^{-1/4}\) in the curvature parameter \(\delta'\) is sharp.
For the cylinder \(x_3=1+x_2^d\varphi(x_2)\), let \(m\) be the order of
vanishing of \(\varphi-\varphi(0)\) at zero. When \(p>d\), the resonant
bound holds for \(q>\max\{p/2,p(d+m)/(p+m)\}\).
This range is sharp in \(q\) up to the endpoint for real-valued cutoffs
that do not vanish at the origin.
\end{abstract}

\section{Introduction}\label{sec:introduction}

The purpose of this paper is to use local smoothing to prove \(L^p(\R^3)\)
bounds for the \(q\)-variation of averages over finite-type surfaces under
nonisotropic dilations. At resonance, we establish sharp \(L^4\) local
smoothing estimates for the associated planar Fourier integral operators.

Let \(a=\{a_t\}_{t>0}\) be a family of complex numbers.
For \(I\subset(0,\infty)\), we define the \(q\)-variation of \(a\) on \(I\) by
\[
 V_{q,I}(a)=
 \sup_{\substack{L\ge1,\ t_0<\cdots<t_L\\ t_i\in I}}
 \left(\sum_{i=0}^{L-1}|a_{t_{i+1}}-a_{t_i}|^q\right)^{1/q},
 \qquad 1\le q<\infty .
\]
For \(q=\infty\) we take \(\sup_{s,t\in I}|a_t-a_s|\).
We omit \(I\) when \(I=(0,\infty)\).
For a family of operators \(\mathcal T=\{T_t\}_{t>0}\), we define
\[
 V_{q,I}(\mathcal T f)(y)
 =V_{q,I}\big(\{T_t f(y)\}_{t\in I}\big),\qquad
 V_q(\mathcal T f)(y)=V_{q,(0,\infty)}(\mathcal T f)(y).
\]
We ask for which pairs \((p,q)\) the estimate
\[
 \|V_q(\mathcal T f)\|_{L^p(\R^3)}
 \le C_{p,q}\|f\|_{L^p(\R^3)}
\]
holds for the families of surface averages defined below.

For finite \(q\), a variation bound controls the number of oscillations
of a given size and yields almost everywhere convergence. Applications
include martingale convergence \cite{Lepingle1976}, pointwise ergodic
theorems \cite{Bourgain1989} and convergence of singular integrals
\cite{JSW2008}.

\subsection{Main results}\label{sec:main-results}

Let \(d\ge2\) be an integer and let \(\varphi\) be smooth and real-valued
near zero. We first consider the cylinders
\(x_3=\kappa+x_2^d\varphi(x_2)\), \(\kappa\in\{0,1\}\).
Assume that for some integer \(m\ge1\),
\begin{equation}\label{eq:finite-type}
 \varphi(0)\ne0,\qquad
 \varphi^{(\ell)}(0)=0\quad(1\le\ell<m),\qquad
 \varphi^{(m)}(0)\ne0 .
\end{equation}
\Needspace{7\baselineskip}
For \(\eta\in C_c^\infty(\R^2)\) supported sufficiently close to the
origin, let \(\mathcal B^{(\kappa)}=\{B_t^{(\kappa)}\}_{t>0}\), where
\begin{equation}\label{eq:B-family}
 B_t^{(\kappa)} f(y)=
 \int_{\mathbb R^2} f\big(y-\delta_t(x_1,x_2,\kappa+x_2^d\varphi(x_2))\big)
 \,\eta(x_1,x_2)\,dx_1\,dx_2 .
\end{equation}

Here the dilations are given by
\[
 \delta_t(x_1,x_2,x_3)=(t^{a_1}x_1,t^{a_2}x_2,t^{a_3}x_3),
 \qquad t>0,\quad a_1,a_2,a_3>0 .
\]
We call the dilation \emph{resonant} if \(a_3=da_2\), so that \(x_3\)
and \(x_2^d\) scale by the same factor.

\begin{theorem}\label{thm:resonant-shifted}
Assume \eqref{eq:finite-type} and \(a_3=da_2\). Then
\begin{equation}\label{eq:B-one}
 \|V_q(\mathcal B^{(1)}f)\|_{L^p(\mathbb R^3)}
 \le C_{p,q}\|f\|_{L^p(\mathbb R^3)}
\end{equation}
whenever
\begin{equation}\label{eq:translated-region}
 p>d,\qquad q>\max\left\{\frac p2,Q_m(p)\right\},
\end{equation}
where
\begin{equation}\label{eq:Qm}
 Q_m(p)=\frac{p(d+m)}{p+m}.
\end{equation}
Conversely, if \eqref{eq:B-one} holds for a real-valued cutoff
\(\eta\) with \(\eta(0,0)\ne0\), then we necessarily have
\(q\ge\max\{p/2,Q_m(p)\}\).
\end{theorem}

\begin{theorem}\label{thm:resonant}
Assume \eqref{eq:finite-type} and \(a_3=da_2\). Then
\begin{equation}\label{eq:B-zero}
 \|V_q(\mathcal B^{(0)}f)\|_{L^p(\mathbb R^3)}\le C_{p,q}\|f\|_{L^p(\mathbb R^3)},
 \qquad p>2,\quad q>\max\{2,p/2\}.
\end{equation}
Conversely, if \eqref{eq:B-zero} holds for a nonnegative cutoff
\(\eta\) with \(\eta(0,0)>0\), then we necessarily have \(q\ge p/2\).
\end{theorem}

For nonresonant dilations, we allow \(\Phi\) to depend on both \(x_1\) and \(x_2\).
Let \(\Omega\) be a neighborhood of the origin in \(\mathbb R^2\), and let
\(\Phi\in C^\infty(\Omega;\mathbb R)\) and \(\eta\in C_c^\infty(\Omega)\).
For \(\kappa\in\{0,1\}\), define \(\mathcal A^{(\kappa)}=\{A_t^{(\kappa)}\}_{t>0}\) by
\begin{equation}\label{eq:A-family}
 A_t^{(\kappa)}f(y)=
 \int_{\mathbb R^2} f\big(y-\delta_t(x_1,x_2,\kappa+x_2^d\Phi(x_1,x_2))\big)
 \,\eta(x_1,x_2)\,dx_1\,dx_2 .
\end{equation}

\begin{theorem}\label{thm:nonresonant-shifted}
Suppose that \(a_3\ne da_2\), \(\Phi(0,0)\ne0\), and
\(\eta\in C_c^\infty(U)\) for a sufficiently small neighborhood
\(U\subseteq \Omega\) of the origin. Then
\begin{equation}\label{eq:A-one}
 \|V_q(\mathcal A^{(1)}f)\|_{L^p(\mathbb R^3)}\le C_{p,q}\|f\|_{L^p(\mathbb R^3)},
 \qquad p>d,\quad q>\max\{d,p/2\}.
\end{equation}
\end{theorem}

\begin{theorem}\label{thm:nonresonant}
Under the assumptions of Theorem~\ref{thm:nonresonant-shifted},
\begin{equation}\label{eq:A-zero}
 \|V_q(\mathcal A^{(0)}f)\|_{L^p(\mathbb R^3)}\le C_{p,q}\|f\|_{L^p(\mathbb R^3)},
 \qquad p>2,\quad q>\max\{2,p/2\}.
\end{equation}
\end{theorem}

\begin{figure}[H]
\phantomsection
\pdfbookmark[2]{The four variation ranges}{ranges}
\begingroup
\definecolor{inkrange}{RGB}{26,70,118}
\definecolor{washrange}{RGB}{218,235,249}
\definecolor{edge}{RGB}{166,65,17}
\definecolor{paleedge}{RGB}{253,232,212}
\newcommand{\rangepanel}[5]{%
\begin{minipage}[t]{.487\linewidth}
\centering
\textbf{Theorem~\ref{#1}}\quad\(\kappa=#2,\ a_3#3 da_2\)\par
\vspace{6pt}
\begin{tikzpicture}[x=10.7cm,y=8.35cm,>=stealth,
 font=\footnotesize,inner sep=1.5pt,
 bound/.style={inkrange,thick,dash pattern=on 3pt off 1.6pt}]
\path[use as bounding box] (-.071,-.069) rectangle (.605,.582);
\coordinate (O) at (0,0);
\coordinate (A) at (.5,.5);
\coordinate (B) at (.25,.5);
\coordinate (C) at (.25,.25);
\coordinate (D) at ({1/#4},{1/#4});
\coordinate (F) at ({1/#4},0);
\coordinate (H) at ({1/(2*#4)},{1/#4});
\coordinate (K) at (.125,.25);
\ifnum#5=1
  \fill[washrange] (O)--(K)--(D)--(F)--cycle;
  \fill[paleedge] (K)--(H)--(D)--cycle;
\else
  \fill[washrange] (O)--(H)--(D)--(F)--cycle;
\fi
\draw[gray!65,thin,densely dotted] (0,.5)--(A)--(.5,0)
 (0,.25)--(C) (.25,0)--(B);
\draw[->] (0,0)--(.576,0) node[right] {$1/p$};
\draw[->] (0,0)--(0,.558) node[above] {$1/q$};
\foreach \x/\val in {.25/{1/4},.5/{1/2}}{
 \draw (\x,0)--(\x,-.008) node[below] {$\val$};
 \draw (0,\x)--(-.006,\x) node[left] {$\val$};}
\ifnum#4=3
 \draw (0,.333333)--(-.006,.333333) node[left] {$1/d$};
 \draw (.333333,0)--(.333333,-.008) node[below] {$1/d$};
 \draw[gray!65,thin,densely dotted] (0,.333333)--(H);
\fi
\ifnum#5=1
  \draw[gray!95,dash dot,thin] (K)--(H)--(D);
  \draw[bound] (O)--(K);
  \draw[edge,very thick,dashed] (K)--(D);
  \draw[edge,thin] (.22,.288)--(.305,.404)--(.35,.404)
    node[right,edge] {$q=Q_m(p)$};
  \fill[edge] (K) circle (1.55pt);
  \node[above left,edge] at (K) {$K$};
  \node[rotate=57,above=1pt,inkrange] at (.061,.122) {$q=p/2$};
\else
  \draw[bound] (O)--(H)--(D);
  \path (O)--(H) node[midway,sloped,above=1pt,inkrange] {$q=p/2$};
  \path (H)--(D) node[midway,below=2pt,inkrange] {$q=\ifnum#4=3 d\else 2\fi$};
\fi
\draw[bound] (D)--(F) node[midway,right=2pt,inkrange] {$p=\ifnum#4=3 d\else 2\fi$};
\foreach \P/\pos in {A/above,B/above,C/below right,O/below left}{
 \fill (\P) circle (1.25pt) node[\pos] {$\P$};}
\end{tikzpicture}
\par\small
\ifnum#5=1 \(p>d,\quad q>\max\{p/2,Q_m(p)\}\)
\else\ifnum#4=3 \(p>d,\quad q>\max\{p/2,d\}\)
\else \(p>2,\quad q>\max\{p/2,2\}\)\fi\fi\par
\end{minipage}}
\centering
\rangepanel{thm:resonant-shifted}{1}{=}{3}{1}\hfill
\rangepanel{thm:resonant}{0}{=}{2}{0}\par
\vspace{9pt}
\rangepanel{thm:nonresonant-shifted}{1}{\ne}{3}{0}\hfill
\rangepanel{thm:nonresonant}{0}{\ne}{2}{0}\par
\vspace{5pt}
\begin{minipage}{\linewidth}
\small
\captionsetup{hypcap=false,font=footnotesize,skip=5pt}
\captionof{figure}{Variation ranges in the \((1/p,1/q)\)-plane for \(d=3\) and \(m=2\).
The blue regions are trapezoidal except in Theorem~\ref{thm:resonant-shifted},
where the orange triangle represents the region lost at resonance compared
with Theorem~\ref{thm:nonresonant-shifted}.}\label{fig:ranges}
\end{minipage}
\par
\endgroup
\end{figure}
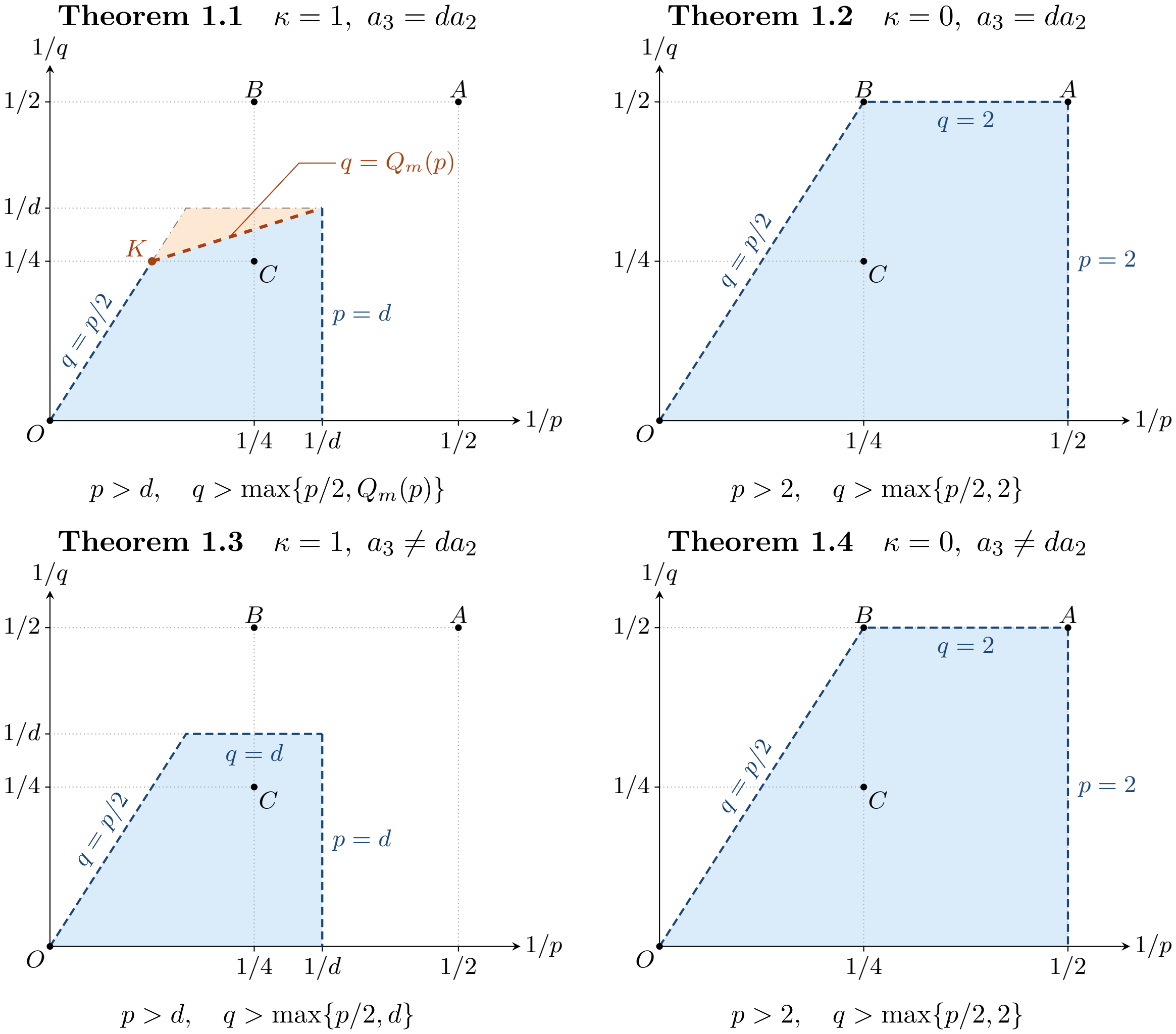
\noindent
The proof of Theorem~\ref{thm:resonant-shifted} leads to a family of planar
Fourier integral operators. Their phases do not satisfy the cinematic
curvature condition uniformly as \(\delta'=2^{-mk}\to0\). We first prove
a local smoothing estimate for the leading time-dependent term.

\pdfbookmark[2]{Theorem 1.5. Local smoothing}{model-bound}
\begin{theorem}\label{thm:pure}
Let \(q\) be smooth, real-valued and positively homogeneous of degree one
on an open cone in \(\R^2\setminus\{0\}\). Fix a compact annular patch in this
cone on which \(D^2q\ne0\). For \(0<\delta'\le1\), \(N\delta'>1\)
and \(t\in I=[1,2]\), define
\begin{equation}\label{eq:pure-op}
 T_N^{\delta'} f(x,t)=\frac{1}{(2\pi)^2}\int_{\R^2}
 e^{i(x\cdot\xi+t\delta' q(\xi))}
 b(t,\xi/N)\wh f(\xi)\dd\xi .
\end{equation}
Assume that \(b\) is measurable in \(t\) and that \(b(t,\cdot)\) is supported
in this patch. For each multi-index \(\alpha\), suppose that
\(\sup_t\|\partial_\eta^\alpha b(t,\eta)\|_\infty\le C_\alpha\)
uniformly in \(N,\delta'\). Then for every \(\varepsilon>0\),
\begin{equation}\label{eq:pure}
 \|T_N^{\delta'} f\|_{L^4(\R^2\times I)}
 \lesssim_\varepsilon (N\delta')^\varepsilon\|f\|_4 .
\end{equation}
Estimate \eqref{eq:pure} is sharp up to the factor \((N\delta')^\varepsilon\).
\end{theorem}

The full phase also contains a time-independent term \(E_d\) and
a remainder. In this case the sharp loss is \((\delta')^{-1/4}\).

\Needspace{7\baselineskip}
\pdfbookmark[2]{Corollary 1.6. The full finite-type phase}{full-bound}
\begin{corollary}[The full finite-type phase]\label{cor:rescaled}
Assume \eqref{eq:finite-type} with \(d\ge2\), \(\varphi(0)=1/d\),
\(a_2=1\) and \(a_3=d\). Set \(\delta=2^{-k}\), \(\delta'=\delta^m\)
and \(u=t^{-m}\in J_m=[2^{-m},1]\).
Choose the real \((d-1)\)st root on the stationary branch under consideration and set
\[
 E_d(\xi')=\frac{d-1}{d}\,\xi_3
 \left(-\frac{\xi_2}{\xi_3}\right)^{\frac{d}{d-1}},\qquad
 q_{d,m}(\xi')=-\frac{\varphi^{(m)}(0)}{m!}\,\xi_3
 \left(-\frac{\xi_2}{\xi_3}\right)^{\frac{d+m}{d-1}}.
\]
After removing the vertical translation, we obtain the phase
\begin{equation}\label{eq:cor-explicit}
 Q^0_{k,d}(y',u^{-1/m},\xi')
 =y'\cdot\xi'+E_d(\xi')+\delta' u q_{d,m}(\xi')
     +\delta'\delta R_k(u,\xi').
\end{equation}
Here \(\delta'\delta R_k\) is the Taylor remainder in
\eqref{eq:critical-expansion} at \(t=u^{-1/m}\).
The function \(R_k\) is homogeneous of degree one in \(\xi'\).
All its derivatives are uniformly bounded on the normalized patch.

For \(\nu=0,1\), let
\[
 Q^{k,\nu}_{u^{-1/m},j}g(y')
 =\frac{1}{(2\pi)^2}\int_{\R^2}
 e^{iQ^0_{k,d}(y',u^{-1/m},\xi')}
 c_{\nu,k,j}(u^{-1/m},\xi')\wh g(\xi')\dd\xi' .
\]
Assume that the amplitudes \(c_{\nu,k,j}(t,2^j\eta)\) are supported
in a fixed compact annular patch of this branch where
\(|\eta|\simeq|\eta_3|\simeq|\eta_2/\eta_3|\simeq1\). Assume also that
\[
 \sup_{\nu,t,j,k}\big\|\partial_\eta^\alpha
 [c_{\nu,k,j}(t,2^j\eta)]\big\|_\infty\le C_\alpha
 \qquad\text{for every multi-index }\alpha .
\]
If \(j>mk\), or equivalently \(2^j\delta'>1\), then for every \(\varepsilon>0\),
\begin{equation}\label{eq:cor-intro}
 \|Q^{k,\nu}_{u^{-1/m},j}g\|_{L^4(\R^2\times J_m,\,dy'\,du)}
 \le C_\varepsilon 2^{\varepsilon j}(\delta')^{-1/4}\|g\|_{L^4(\R^2)},
 \qquad \nu=0,1 .
\end{equation}
The constant is independent of \(j,k,\nu\) for \(k\ge k_0\).
For this class of amplitudes, the exponent \(1/4\) is sharp even if we
allow the factor \(2^{\varepsilon j}\) for every \(\varepsilon>0\).
\end{corollary}

\begin{remark}[The critical variation exponent]
The region in Theorem~\ref{thm:resonant-shifted} differs from the
trapezoids in Theorems~\ref{thm:resonant}--\ref{thm:nonresonant}.
For the fixed cylinder \(x_3=1+x_2^d\varphi(x_2)\),
Theorems~\ref{thm:resonant-shifted} and~\ref{thm:nonresonant-shifted} give
\[
 p>d,\qquad
 q>\begin{cases}
 \max\{p/2,Q_m(p)\}, & a_3=da_2,\\[2pt]
 \max\{p/2,d\}, & a_3\ne da_2,
 \end{cases}
 \qquad Q_m(p)=\frac{p(d+m)}{p+m}.
\]
Thus the dilation can affect the critical variation exponent as much
as the geometry of the surface. At resonance,
this exponent tends to \(p\) as \(m\to\infty\) for each fixed \(p>d\).
For real cutoffs with \(\eta(0,0)\ne0\), the resonant bound is sharp
in \(q\) up to the endpoint.

Li's maximal estimates \cite[Theorems~1.8--1.11]{Li2018} give the same
\(p\)-range for \(a_3=da_2\) and \(a_3\ne da_2\), namely \(p>2\) for
\(\kappa=0\) and \(p>d\) for \(\kappa=1\).
For which other finite-type hypersurfaces do nonisotropic dilations
affect the critical exponent for \(q\)? We are particularly interested
in the case where the tangent plane does not pass through the origin.
\end{remark}

\begin{remark}[Sharp local smoothing at resonance]
The phase \(y'\cdot\xi'+\delta'u q_{d,m}(\xi')\) does not satisfy the
cinematic curvature condition uniformly as \(\delta'\to0\).
The \(L^4\) estimate in Theorem~\ref{thm:pure} is sharp up to the factor
\((2^j\delta')^\varepsilon\). Adding \(E_d(\xi')\) leaves the
curvature unchanged but forces a loss of \((\delta')^{-1/4}\),
even when \(R_k=0\).

For the full phase \eqref{eq:cor-explicit}, Corollary~\ref{cor:rescaled}
improves Li's estimate \cite[Theorem~2.14]{Li2018}
and gives the sharp exponent \(1/4\). For \(\lambda=2^j\delta'\),
the two \(L^4\) bounds are
\[
 \begin{aligned}
 \text{Li}\quad&
 \lambda^{1/8+\varepsilon_1}(\delta')^{-1/2-\varepsilon_2}
 =2^{(1/8+\varepsilon_1)j}(\delta')^{-3/8+\varepsilon_1-\varepsilon_2},\\
 \text{Corollary~\ref{cor:rescaled}}\quad&
 2^{\varepsilon j}(\delta')^{-1/4}.
 \end{aligned}
\]
Up to arbitrarily small powers, we remove the factor \(2^{j/8}\) and
reduce the exponent of \((\delta')^{-1}\) from \(3/8\) to \(1/4\).
Li applies the estimate for \(j>9mk\). Our bound holds for all \(j>mk\).
\end{remark}

\subsection{Background}\label{sec:related}

Spherical averages illustrate how variation estimates strengthen
maximal estimates. For \(n\ge2\), let
\(\mathcal A^{\mathrm{sp}}=\{A_t^{\mathrm{sp}}\}_{t>0}\), where
\[
 A_t^{\mathrm{sp}}f(y)
 =\int_{\mathbb S^{n-1}} f(y-t\omega)\,d\sigma(\omega),\qquad y\in\R^n,
\]
and \(\sigma\) is normalized surface measure. The maximal operator
measures the size of these averages, while the \(q\)-variation measures
how much they oscillate as the radius varies. Since
\[
 \sup_{t>0}|A_t^{\mathrm{sp}}f|
 \le |A_1^{\mathrm{sp}}f|+V_q(\mathcal A^{\mathrm{sp}}f),
\]
an \(L^p\) variation bound implies the corresponding maximal bound.

For \(p>n/(n-1)\), Stein \cite{Stein1976} proved the maximal bound
in dimensions \(n\ge3\), and Bourgain \cite{Bourgain1986} proved it
for \(n=2\). For the same range of \(p\), Jones, Seeger and Wright
\cite[Theorem~1.4]{JSW2008} proved the variation estimate
\[
 \|V_q(\mathcal A^{\mathrm{sp}}f)\|_{L^p(\R^n)}
 \lesssim_{p,q,n}\|f\|_{L^p(\R^n)},
 \qquad q>\max\{2,p/n\}.
\]
For \(p>2n\), they also showed that \(q\ge p/n\) is necessary.
At \(q=p/n\), Beltran, Oberlin, Roncal, Seeger and Stovall
\cite{BORSS2022} obtained a restricted weak-type estimate for
\(n\ge3\) and \(p>2n\).

For surfaces whose curvature can vanish, the range of \(p\) for the maximal
operator may depend on the order of contact with the tangent plane
\cite{SS1985,IKM2010}. For the plane curve \((s,1+s^d\varphi(s))\),
Iosevich \cite{Iosevich1994} obtained the maximal bound for \(p>d\)
under radial dilations. The choice of dilations also matters.
For example, the map \((x_1,x_2)\mapsto(tx_1,t^dx_2)\) preserves the curve
\((s,cs^d)\) studied in \cite{SteinCurves1976}, but it sends
\((s,s^d\varphi(s))\) to \((r,r^d\varphi(r/t))\), where \(r=ts\).
Li \cite{Li2018} treated the resulting maximal operators in the plane
and in \(\R^3\). For related \(L^p\)-improving estimates, see
Li, Wang and Zhai \cite{LWZ2022}.

For variation estimates, the effects of translation and dilation can
be seen separately in the results of Nie
\cite[Theorems~1.1 and~1.2]{Nie2026}. Under \eqref{eq:finite-type},
the following parametrizations give the indicated ranges of \((p,q)\).
\[
 \begin{array}{lll}
 (ts,t(1+s^d\varphi(s))) & p>d, & q>\max\{d,p/2\},\\[2pt]
 (ts,ts^d\varphi(s)) & p>1, & q>\max\{2,p/2\},\\[2pt]
 (ts,t^ds^d\varphi(s)) & p>2, & q>\max\{2,p/2\}.
 \end{array}
\]
Translation can change the threshold for \(q\) in the first two rows,
whereas the last two rows have the same threshold. In
Theorem~\ref{thm:resonant-shifted}, the combination of translation
and resonant dilation brings the order \(m\) into the bound for \(q\).

For hypersurfaces with \(k\) nonzero principal curvatures at the
reference point, Nie and Wang \cite[Theorem~1.1]{NW2026} obtained
variation bounds under isotropic dilations in the range
\[
 q>2,\qquad \frac{k+1}{k}<p<q(k+1).
\]
They also estimated the dependence of the operator norm on the vertical
translation. Taking \(k=1\) gives the isotropic case of
Theorems~\ref{thm:nonresonant-shifted} and~\ref{thm:nonresonant} when
\(d=2\).

For variation on a dyadic interval, we use local smoothing to exploit
integration in time. Sogge \cite{Sogge1991} and Mockenhaupt, Seeger
and Sogge \cite{MSS1992} used local smoothing to study maximal
operators. The latter authors developed the theory for Fourier
integral operators satisfying the cinematic curvature condition
\cite{MSS1993}.

In two space
dimensions, Guth, Wang and Zhang \cite{GWZ2020} proved the sharp
\(L^4\) cone square function estimate and deduced local smoothing for
the wave equation. Gao, Liu, Miao and Xi \cite{GLMX2023} extended
the square function estimate to variable coefficients. For operators
of order zero at frequency \(2^j\), the resulting \(L^4\) space-time
bound has a loss of \(2^{\varepsilon j}\) for any \(\varepsilon>0\),
compared with \(2^{j/4}\) at fixed time. In Theorem~\ref{thm:resonant-shifted},
the curvature tends to zero with \(\delta'\), so we need bounds
that record this dependence, as in Kung~\cite{Kung2006} and Li~\cite{Li2018}.

\subsection{Main ideas and organization}\label{sec:strategy}

\paragraph{Dependence of the critical variation exponent on the dilations.}
In Theorem~\ref{thm:resonant-shifted}, \(q>Q_m(p)\) excludes the orange triangle in
Figure~\ref{fig:ranges}. For \(1\le j\le mk\), we interpolate
Plancherel's \(L^2\) estimate with the \(L^\infty\) bound from angular
decomposition. For \(j>mk\), we use local smoothing from
Corollary~\ref{cor:rescaled}. Summing first in \(j\) and then in \(k\)
gives the condition \(q>Q_m(p)\). Testing with a sum of smooth cutoffs to
the disjoint curved strips of thickness \(\delta^{d+m}\) in
Figure~\ref{fig:necessary-condition-bands} yields the necessary condition
\(q\ge Q_m(p)\).

\paragraph{Sharp local smoothing for the full finite-type phase.}
Corollary~\ref{cor:rescaled} gives the sharp \(L^4\) loss \((\delta')^{-1/4}\).
In Theorem~\ref{thm:pure}, setting \(x=\delta' X\) and \(\zeta=\delta'\xi\)
reduces the phase to \(X\cdot\zeta+tq(\zeta)\).
With \(E_d\) present, we set \(v=\delta'u\) and apply Lemma~\ref{lem:GLMX}
after localization, since \(E_d\) leaves the spacetime gradient unchanged.
We absorb the remainder into a multiplier when \(2^j\delta'\delta\le1\)
and otherwise linearize it on sectors to compare local energies
\cite[Theorem~2.4]{GLMX2023}.
For the matching lower bound, we cancel \(E_d\) by multiplying a
frequency cutoff by \(e^{-iE_d(\xi')}\).

Section~\ref{sec:preliminaries} collects the preliminary estimates.
Sections~\ref{sec:shifted-resonant-proof}--\ref{sec:nonresonant-proof}
prove Theorems~\ref{thm:resonant-shifted}--\ref{thm:nonresonant} in order.
In Appendices~\ref{app:model-phase} and~\ref{app:full-phase}, we prove
Theorem~\ref{thm:pure} and Corollary~\ref{cor:rescaled}, respectively,
and establish the sharpness of each estimate.

\subsection{Notation}\label{sec:notation}
We first prove the estimates for Schwartz functions. We use the Fourier transform
\[
 \widehat f(\xi)=\int_{\mathbb R^n}e^{-ix\cdot\xi}f(x)\,dx,\qquad
 f(x)=(2\pi)^{-n}\int_{\mathbb R^n}e^{ix\cdot\xi}\widehat f(\xi)\,d\xi.
\]
We write \(y'=(y_2,y_3)\), \(\xi'=(\xi_2,\xi_3)\), and
\(\|\cdot\|_p=\|\cdot\|_{L^p}\) when the underlying space is clear.
We write \(\|T\|_{p\to p}\) for the \(L^p\) operator norm.
Calligraphic letters denote families of operators. For example,
\(\mathcal B_j^{k,\mathrm{main}}
=\{B_{t,j}^{k,\mathrm{main}}\}_{t>0}\).

For \(A,B\ge0\), \(A\lesssim B\) means \(A\le CB\), \(A\gtrsim B\)
means \(B\lesssim A\), and \(A\simeq B\) means both inequalities hold.
Subscripts indicate dependence on parameters, as in
\(A\lesssim_\varepsilon B\) for \(A\le C_\varepsilon B\) and
\(A\lesssim_{p,q} B\) for \(A\le C_{p,q}B\). We use the same convention
for \(O(\cdot)\). Unless stated otherwise, constants may depend on the
fixed exponents, profiles and cutoffs, but are uniform in the dyadic
indices and scales.

\section{Preliminaries}\label{sec:preliminaries}
Let \(\mathcal T=\{T_t\}_{t>0}\) be a family of operators and write
\(V_q(\mathcal T f)(x)=V_q(\{T_t f(x)\}_{t>0})\).
We first measure the variation within each dyadic interval.
For \(2\le q<\infty\) and \(I_\ell=[2^\ell,2^{\ell+1}]\), \(\ell\in\Z\), put
\[
 V_{q,I_\ell}(\mathcal T f)(x)
 :=\sup_{\substack{L\ge1\\2^\ell\le t_0<\cdots<t_L\le2^{\ell+1}}}
 \left(\sum_{i=0}^{L-1}
 |T_{t_{i+1}}f(x)-T_{t_i}f(x)|^q\right)^{1/q}.
\]
The \emph{short variation} combines these local variations in \(\ell^q\),
\[
 \Vsh_q(\mathcal T f)(x)
 :=\left(\sum_{\ell\in\Z}
 \big[V_{q,I_\ell}(\mathcal T f)(x)\big]^q\right)^{1/q}.
\]
The \emph{long variation} is the variation along the dyadic times,
\[
 \Vdy_q(\mathcal T f)(x)
 :=\sup_{\substack{L\ge1,\ \ell_0<\cdots<\ell_L\\ \ell_i\in\Z}}
 \left(\sum_{i=0}^{L-1}
 |T_{2^{\ell_{i+1}}}f(x)-T_{2^{\ell_i}}f(x)|^q\right)^{1/q}.
\]
For \(q=\infty\), replace the \(\ell^q\) norms by suprema.

\begin{lemma}[{\cite[Lemma~2.1]{Nie2026}}]
For \(q>2\),
\begin{equation}\label{eq:LS}
 V_q(\mathcal T f)(x)\lesssim_q \Vsh_q(\mathcal T f)(x)+\Vdy_q(\mathcal T f)(x).
\end{equation}
\end{lemma}

\begin{lemma}[{\cite[Theorem~1.1]{JSW2008}}]
\label{lem:long}Let \(\sigma\) be a compactly supported finite Borel measure on
\(\mathbb R^n\), and let \(P\) be a real \(n\times n\) matrix whose
eigenvalues have positive real parts. Define \(t^P=\exp((\log t)P)\) and
\begin{equation}\label{eq:dilated-measure}
 U_t f(x)=\int_{\mathbb R^n}f(x-t^P y)\,d\sigma(y)
 =f*\sigma_t(x),\qquad \mathcal U=\{U_t\}_{t>0}.
\end{equation}
If \(|\widehat\sigma(\xi)|\lesssim(1+|\xi|)^{-b}\) for some \(b>0\), then
\begin{equation}
 \|V_q^{\rm dyad}(\mathcal U f)\|_{L^p(\mathbb R^n)}
 \lesssim_{p,q}\|f\|_{L^p(\mathbb R^n)},\qquad 1<p<\infty,\quad q>2.
\end{equation}
\end{lemma}

\begin{lemma}[{\cite[Lemma~6.1]{JSW2008}}]
\label{lem:short}Let \(\mathcal U\) be the family in \eqref{eq:dilated-measure}.
If \(|\widehat\sigma(\xi)|\lesssim(1+|\xi|)^{-b}\) for some \(b>(n+1)/2\), then
\begin{equation}
 \|V_2^{\rm sh}(\mathcal U f)\|_{L^p(\mathbb R^n)}
 \lesssim_p\|f\|_{L^p(\mathbb R^n)},\qquad 1<p<\infty .
\end{equation}
The same estimate holds for Schwartz convolution kernels, uniformly
for families with bounded Schwartz seminorms.
\end{lemma}

\begin{lemma}[{\cite[Lemma~2.6]{Nie2026}}]
Let \(I\subset(0,\infty)\) be a closed interval and \(F\in C^1(I)\).
For \(1\le r<\infty\) and \(1/r+1/r'=1\),
\begin{equation}
 \label{eq:sobolev}V_{r,I}(F)\lesssim_r
 \|F\|_{L^r(I)}^{1/r'}\|F'\|_{L^r(I)}^{1/r}.
\end{equation}
\end{lemma}

\begin{lemma}[{\cite[Lemma~2.7]{Nie2026}}]
\label{lem:Nie-vector-multiplier}
Let $n\ge1$, $p>2$, and let $\{m_s\}_{1\le s\le2}$ be
Fourier multipliers on $\R^n$ supported in $\{\xi:1<|\xi|<2\}$.
Suppose that for some $A,B>0$,
\[
 \sup_{1\le s\le2}\|\partial_\xi^\alpha m_s\|_{L^\infty}
 \le B,\qquad |\alpha|\le n+1,
\]
and, writing
$\mathcal M_{s,j}f=\mathcal F^{-1}[m_s(2^j\cdot)\widehat f]$,
\begin{equation}\label{eq:Nie-vec-assumptions}
 \sup_{j\in\Z}
 \left\|\left(\int_1^2|\mathcal M_{s,j}f|^2\,\dd s\right)^{1/2}
 \right\|_{L^r(\R^n)}
 \le A\|f\|_{L^r(\R^n)},\qquad r=2,p.
\end{equation}
Then
\begin{equation}\label{eq:Nie-vec-conclusion}
 \left\|\left(\sum_{j\in\Z}\int_1^2
 |\mathcal M_{s,j}f|^2\,\dd s\right)^{1/2}\right\|_{L^p(\R^n)}
 \lesssim_p A\log\!\left(2+\frac BA\right)\|f\|_{L^p(\R^n)}.
\end{equation}
\end{lemma}

\begin{lemma}[Local smoothing {\cite[Theorem~1.4]{GLMX2023}}]\label{lem:GLMX}
Let \(\lambda\ge1\) and
\[
 F_\lambda g(y',t)=\frac1{(2\pi)^2}
 \int_{\mathbb R^2} e^{i\phi(y',t,\xi')}c_\lambda(y',t,\xi')
 \widehat g(\xi')\,d\xi'.
\]
Assume \(\phi\) is smooth, homogeneous of degree one in \(\xi'\),
and satisfies the cinematic curvature condition. Let
\(c_\lambda\in S^0\) uniformly, with fixed compact support in
\((y',t)\) and \(|\xi'|\simeq\lambda\). Then, for every \(\varepsilon>0\),
\begin{equation}\label{eq:glmxfixed}
 \|F_\lambda g\|_{L^4(\mathbb R^2\times[1,2])}
 \lesssim_\varepsilon \lambda^\varepsilon\|g\|_{L^4(\mathbb R^2)} .
\end{equation}
The estimate is uniform under common support, symbol and curvature bounds.
\end{lemma}

For the wave phase \(y'\cdot\xi'+t|\xi'|\), Guth, Wang and Zhang
\cite[Theorems~1.1 and~1.2]{GWZ2020} deduced the \(L^4\) estimate
from their sharp cone square function inequality. In particular, if
\(\supp\wh g\subset\{|\xi'|\simeq\lambda\}\), then
\[
 \|e^{it|D|}g\|_{L^4(\R^2\times[1,2])}
 \lesssim_\varepsilon \lambda^\varepsilon\|g\|_4 .
\]
Lemma~\ref{lem:GLMX} gives the corresponding local estimate for
variable coefficients.

\begingroup
\setlength{\abovedisplayskip}{8pt plus 2pt minus 4pt}
\setlength{\belowdisplayskip}{8pt plus 2pt minus 4pt}
\section{Proof of Theorem~\texorpdfstring{\ref{thm:resonant-shifted}}{1.1}}\label{sec:shifted-resonant-proof}

\proofsubsection{The proof of the sufficient condition}\label{sec:shifted-res-suff}
Write \(B_t=B_t^{(1)}\) and \(\mathcal B=\mathcal B^{(1)}\).
By reparametrizing time and scaling \(y_3\) by
\(c_\varphi=(d\varphi(0))^{-1}\), we may assume
\[
 a=a_1/a_2,\qquad \delta_t y=(t^ay_1,ty_2,t^dy_3),\qquad
 x_3=c_\varphi+x_2^d\varphi(x_2),\quad \varphi(0)=1/d .
\]
Expanding \(\eta\) in a Fourier series on a slightly larger rectangle
reduces the proof to \(\eta(x_1,x_2)=\eta_1(x_1)\eta_2(x_2)\).

\subsubsection{Long variation and dyadic reduction}
Let \(\sigma\) be the measure on the graph given by
\[
 \mathrm d\sigma(x)=\eta_1(x_1)\eta_2(x_2)\dd x_1\dd x_2,
 \qquad x=(x_1,x_2,c_\varphi+x_2^d\varphi(x_2)).
\]
Then \(B_1 f=f*\sigma\) and
\begin{equation}\label{eq:res-sigma}
 \wh\sigma(\xi)=e^{-ic_\varphi\xi_3}\wh\eta_1(\xi_1)
 \int_\R e^{-i[\xi_2 x_2+\xi_3 x_2^d\varphi(x_2)]}\eta_2(x_2)\dd x_2 .
\end{equation}
On \(\supp\eta_2\), we have \(\big|\partial_{x_2}^d(x_2^d\varphi(x_2))\big|\gtrsim1\).
We use van der Corput's lemma in the first case below and integrate by parts in the second.
\[
 |\wh\sigma(\xi)|\lesssim (1+|\xi_1|)^{-1}
 \begin{cases}
 (1+|\xi_3|)^{-1/d},&|\xi_2|\le C|\xi_3|,\\
 (1+|\xi_2|)^{-1},&|\xi_2|>C|\xi_3|
 \end{cases}
 \lesssim (1+|\xi|)^{-1/d}.
\]
Hence Lemma~\ref{lem:long} gives
\begin{equation}\label{eq:display-047}
 \|\Vdy_q(\mathcal B f)\|_p\lesssim\|f\|_p,
 \qquad 1<p<\infty,\quad q>2 .
\end{equation}
Since \(\Vsh_q\) decreases as \(q\) increases, \eqref{eq:LS} reduces the
problem to bounding the short variation for
\[
 p>d,\qquad \max\{p/2,Q_m(p)\}<q\le p .
\]
Choose \(\rho\in C_c^\infty(\R\setminus\{0\})\) such that
\[
 \supp\rho\subset\{x_2:1/2\le|x_2|\le2\},\qquad
 \sum_{k\in\Z}\rho(2^kx_2)=1\quad(x_2\ne0).
\]
Since \(\eta_2\) is supported sufficiently close to zero, only terms
with \(k\ge k_0\) occur. Set
\[
 \delta=2^{-k},\qquad \delta'=\delta^m=2^{-mk},\qquad N_k=2^{dk}.
\]
On the \(k\)th piece, we replace \(x_2\) by \(\delta x_2\) and obtain
\begin{equation}\label{eq:res-conjugation}
 B_t=\sum_{k\ge k_0}2^{-k}U_{k,p}B_t^k U_{k,p}^{-1},\qquad
 U_{k,p}f(y)=2^{k(d+1)/p}f(y_1,2^ky_2,2^{dk}y_3),
\end{equation}
where
\begin{equation}\label{eq:display-072}
\begin{aligned}
 B_t^k f(y)&=\int_{\R^2} f\bigl(y_1-t^a x_1,y_2-tx_2,
       y_3-t^d[c_\varphi N_k+x_2^d\varphi(\delta x_2)]\bigr)\\
 &\hspace{3em}\times\eta_1(x_1)\eta_2(\delta x_2)\rho(x_2)\dd x_1\dd x_2 .
\end{aligned}
\end{equation}
By subadditivity and the fact that \(U_{k,p}\) is an \(L^p\) isometry,
\begin{equation}\label{eq:display-048}
 \|\Vsh_q(\mathcal B f)\|_p\le
 \sum_{k\ge k_0}2^{-k}\|\Vsh_q(\mathcal B^k)\|_{p\to p}\|f\|_p .
\end{equation}

Write \(\tdeltat\xi'=(t\xi_2,t^d\xi_3)\) and let
\begin{equation}\label{eq:resonant-multiplier}
 \wh\mu_{k,d}(\tdeltat\xi')=\int_\R
 e^{-i[t\xi_2 x_2+t^d\xi_3 x_2^d\varphi(\delta x_2)]}
 \eta_2(\delta x_2)\rho(x_2)\dd x_2 .
\end{equation}
To decompose in the last two frequency variables, choose
\(\beta\in C_c^\infty((1/2,2))\) and define \(\psi_0\) so that
\[
 \sum_{j\in\Z}\beta(2^{-j}r)=1\quad(r>0),\qquad
 \psi_0(r)=1-\sum_{j\ge1}\beta(2^{-j}r)\quad(r\ge0).
\]
This gives the decomposition
\[
 B_t^k=B_{t,0}^k+\sum_{j\ge1}B_{t,j}^k,
\]
where the low-frequency block is
\begin{equation}\label{eq:res-low-block}
\begin{aligned}
 B_{t,0}^k f(y)&=\frac1{(2\pi)^3}\int_{\R^3}e^{iy\cdot\xi}
 \wh\eta_1(t^a\xi_1)e^{-ic_\varphi N_kt^d\xi_3}
 \wh\mu_{k,d}(\tdeltat\xi')\\
 &\hspace{3em}\times\psi_0(|\tdeltat\xi'|)\wh f(\xi)\dd\xi ,
\end{aligned}
\end{equation}
and, for \(j\ge1\),
\begin{equation}\label{eq:display-073}
\begin{aligned}
 B_{t,j}^k f(y)&=\frac1{(2\pi)^3}\int_{\R^3}e^{iy\cdot\xi}
 \wh\eta_1(t^a\xi_1)e^{-ic_\varphi N_kt^d\xi_3}
 \wh\mu_{k,d}(\tdeltat\xi')\\
 &\hspace{3em}\times\beta(2^{-j}|\tdeltat\xi'|)\wh f(\xi)\dd\xi .
\end{aligned}
\end{equation}

To see the \(L^p\) bound for \eqref{eq:res-low-block}, let
\(K_k=\mathcal F^{-1}_{\R^2}[\wh\mu_{k,d}\,\psi_0(|\cdot|)]\).
The measures \(\mu_{k,d}\) have uniformly bounded mass and compact
support in a fixed set, so the \(K_k\) are uniformly Schwartz.
Since \(B_{t,0}^k\) is convolution with a translate of the
\(L^1\)-normalized dilate of \(\eta_1\otimes K_k\), Young's inequality gives
\[
 \sup_{t>0}\|B_{t,0}^k f\|_p
 \le \|\eta_1\|_1\|K_k\|_1\|f\|_p\lesssim\|f\|_p,
 \qquad 1\le p\le\infty .
\]

\subsubsection{Stationary phase and planar reduction}
For \(t\in I=[1,2]\) and \(\xi_3\ne0\), put
\[
 s=-\frac{\xi_2}{t^{d-1}\xi_3},\qquad
 \Phi(s,x_2,\delta)=-sx_2+x_2^d\varphi(\delta x_2).
\]
We treat \(x_2>0\) and \(x_2<0\) separately. At \(\delta=0\),
the critical point equation is \(x_2^{d-1}=s\). At every solution
in \(\supp\rho\),
\[
 \partial_{x_2}^2\Phi(s,x_2,0)=(d-1)x_2^{d-2}\ne0 .
\]
The implicit function theorem therefore gives a smooth critical point
\(x_*(s,\delta)\) near each such solution. By compactness, for small
\(\delta\) we have
\begin{equation}\label{eq:display-052}
 0<c\le |\partial_{x_2}^2\Phi(s,x_*(s,\delta),\delta)|\le C .
\end{equation}
We now set \(\widetilde\Phi(s,\delta)=\Phi(s,x_*(s,\delta),\delta)\).
Here \(|s|\simeq1\), so \(|t^d\xi_3|\simeq|\tdeltat\xi'|\). Applying stationary phase in \(x_2\) gives
\begin{equation}\label{eq:display-053}
 \wh\mu_{k,d}(\tdeltat\xi')
 =e^{-it^d\xi_3\widetilde\Phi(s,\delta)}
 \frac{\chi_d(s)A_{k,d}(\tdeltat\xi')}{(1+|\tdeltat\xi'|)^{1/2}}
 +R_{k,d}(\tdeltat\xi').
\end{equation}
We sum over the stationary branches. The cutoff \(\chi_d\) selects the
critical range of \(s\). We include the nonstationary part in \(R_{k,d}\).
For all \(\alpha,L\),
\begin{equation}\label{eq:resonant-symbols}
\begin{aligned}
 |\partial_{\xi'}^\alpha A_{k,d}(\xi')|&\le C_\alpha(1+|\xi'|)^{-|\alpha|},\\
 |\partial_{\xi'}^\alpha R_{k,d}(\xi')|&\le C_{\alpha,L}(1+|\xi'|)^{-L}.
\end{aligned}
\end{equation}
On the chosen branch,
\[
 x_*(s,0)=t^{-1}(-\xi_2/\xi_3)^{1/(d-1)},
 \qquad x_*(s,\delta)=x_*(s,0)+O(\delta^m).
\]
Using \eqref{eq:finite-type} and \eqref{eq:display-052}, we expand the
critical value at \(\delta=0\) to obtain
\begin{equation}\label{eq:critical-expansion}
 -t^d\xi_3\widetilde\Phi(s,\delta)=
 E_d(\xi')+\delta^m t^{-m}q_{d,m}(\xi')+\delta^{m+1}R_{d,m}(t,\xi',\delta),
\end{equation}
where
\begin{equation}\label{eq:resonant-phase-parts}
 E_d(\xi')=\frac{d-1}{d}\,\xi_3
 \bigl(-\tfrac{\xi_2}{\xi_3}\bigr)^{\frac{d}{d-1}},\qquad
 q_{d,m}(\xi')=-\frac{\varphi^{(m)}(0)}{m!}\,\xi_3
 \bigl(-\tfrac{\xi_2}{\xi_3}\bigr)^{\frac{d+m}{d-1}}.
\end{equation}
Here \(R_{d,m}\) is homogeneous of degree one in \(\xi'\)
with uniform \(C^\infty\) bounds on the unit annulus.

Substituting \eqref{eq:display-053} into \eqref{eq:display-073}, we obtain
\begin{equation}\label{eq:res-split}
 B_{t,j}^k=B_{t,j}^{k,\mathrm{main}}+B_{t,j}^{k,\mathrm{err}},
 \qquad j\ge1 .
\end{equation}
The translation contributes the factor \(e^{-ic_\varphi N_kt^d\xi_3}\).
For \(d<q\le p\) and \(q\ge p/2\), applying \eqref{eq:sobolev}
and the rescaled argument of Lemma~\ref{lem:Nie-vector-multiplier}
to the smooth kernels from \eqref{eq:res-low-block} and
\eqref{eq:resonant-symbols} gives
\begin{align}
 \sum_{k\ge k_0}2^{-k}\|\Vsh_q(\mathcal B_0^k)\|_{p\to p}
 &\lesssim\sum_{k\ge k_0}(1+k)^C2^{-k(1-d/q)}<\infty,
 \label{eq:display-074}\\
 \sum_{k\ge k_0}2^{-k}\sum_{j\ge1}\|\Vsh_q(\mathcal B_j^{k,\mathrm{err}})\|_{p\to p}
 &\lesssim\sum_{k\ge k_0}(1+k)^C2^{-k(1-d/q)}<\infty .
 \label{eq:display-075}
\end{align}
It remains to prove
\begin{equation}\label{eq:principal}
 \sum_{k\ge k_0}2^{-k}\sum_{j\ge1}
 \|\Vsh_q(\mathcal B_j^{k,\mathrm{main}})\|_{p\to p}<\infty.
\end{equation}

For \(t\in I\), substituting \(t^{-a}x_1\) for \(x_1\) gives
\begin{equation}\label{eq:translated-reduction}
 B_{t,j}^{k,\mathrm{main}}f(y_1,y')
 =\int_\R w_t(x_1)T_{t,j}^{k,d}[f(y_1-x_1,\cdot)](y')\dd x_1,
\end{equation}
where, for some fixed \(\eta_0\in C_c^\infty(\R)\),
\begin{equation}\label{eq:display-060}
 w_t(x_1)=t^{-a}\eta_1(x_1/t^a),\qquad
 |w_t(x_1)|+|t\partial_t w_t(x_1)|\le\eta_0(x_1).
\end{equation}
The planar operator and its time derivative are
\begin{equation}
\begin{aligned}
 T_{t,j}^{k,d}g(y')&=\frac1{(2\pi)^2}\int_{\R^2}e^{i\widetilde Q_{k,d}(y',t,\xi')}
 a_{t,j}^{k,d}(\xi')\wh g(\xi')\dd\xi',\\
 t\partial_tT_{t,j}^{k,d}g(y')&=\frac1{(2\pi)^2}\int_{\R^2}e^{i\widetilde Q_{k,d}(y',t,\xi')}
 b_{t,j}^{k,d}(\xi')\wh g(\xi')\dd\xi'.
\end{aligned}\label{eq:display-076}
\end{equation}
Both integrals have the same phase,
\begin{equation}\label{eq:translated-phase}
\begin{aligned}
 \widetilde Q_{k,d}(y',t,\xi')&=y'\cdot\xi'-t^d\xi_3[c_\varphi N_k+\widetilde\Phi(s,\delta)]\\
  &=Q^0_{k,d}(y',t,\xi')-c_\varphi N_kt^d\xi_3,\qquad s=-\frac{\xi_2}{t^{d-1}\xi_3}.
\end{aligned}
\end{equation}
Expanding \(-t^d\xi_3\widetilde\Phi(s,\delta)\) in \eqref{eq:translated-phase}
by \eqref{eq:critical-expansion}, we obtain the unshifted phase
\[
 Q^0_{k,d}(y',t,\xi')=y'\cdot\xi'+E_d(\xi')
 +\delta^m t^{-m}q_{d,m}(\xi')
 +\delta^{m+1}R_{d,m}(t,\xi',\delta).
\]
The amplitudes are
\begin{equation}
\begin{aligned}
 a_{t,j}^{k,d}(\xi')&=\frac{\chi_d(s)A_{k,d}(\tdeltat\xi')}{(1+|\tdeltat\xi'|)^{1/2}}
 \beta(2^{-j}|\tdeltat\xi'|),\\
 b_{t,j}^{k,d}(\xi')&=i(t\partial_t\widetilde Q_{k,d})a_{t,j}^{k,d}+t\partial_t a_{t,j}^{k,d}.
\end{aligned}\label{eq:translated-amplitudes}
\end{equation}
By \eqref{eq:resonant-symbols} and \eqref{eq:critical-expansion},
\[
 |a_{t,j}^{k,d}|+|t\partial_t a_{t,j}^{k,d}|\lesssim2^{-j/2},\qquad
 |b_{t,j}^{k,d}|\lesssim N_k 2^{j/2}.
\]
Set \(G_{t,j}^{x_1,k}=w_t(x_1)T_{t,j}^{k,d}\) and
\(\mathcal G_j^{x_1,k}=\{G_{t,j}^{x_1,k}\}_{t\in I}\).
Suppose that, for some \(C_{j,k}\) independent of \(x_1\),
\begin{equation}\label{eq:planar}
 \|V_{r,I}(\mathcal G_j^{x_1,k}g)\|_{L^p(\R^2)}
 \le C_{j,k}\eta_0(x_1)\|g\|_{L^p(\R^2)}.
\end{equation}
By subadditivity, we can move the variation inside the integral in
\eqref{eq:translated-reduction}. Minkowski's inequality and translation
invariance in \(y_1\) then give
\begin{equation}\label{eq:planar-reduction}
 \|V_{r,I}(\mathcal B_j^{k,\mathrm{main}}f)\|_{L^p(\R^3)}
 \le C_{j,k}\|\eta_0\|_1\|f\|_{L^p(\R^3)} .
\end{equation}
The same argument applies to the \(L^r(I,\dd t/t)\) norms of
\((t\partial_t)^hG_{t,j}^{x_1,k}g\), \(h=0,1\).

\Needspace{10\baselineskip}
\subsubsection{Endpoint estimates and globalization}
\begin{lemma}[Global endpoint bounds]\label{lem:translated-global}
Under the hypotheses of Theorem~\ref{thm:resonant-shifted}, for \(j\ge1\), \(k\ge k_0\), and every \(\varepsilon>0\),
\begingroup
\setlength{\abovedisplayskip}{0pt}
\setlength{\belowdisplayskip}{0pt}
\setlength{\abovedisplayshortskip}{0pt}
\setlength{\belowdisplayshortskip}{0pt}
\hypersetup{hypertexnames=true}
\newcommand{\translatedendpointleft}[3]{%
 \mathmakebox[4.8cm][l]{\mathmakebox[3.3cm][r]{#1}%
 \mathrel{\mathmakebox[0.9cm][l]{\lesssim_{#2}}}#3}}
\begin{empheq}[left={\translatedendpointleft
 {\|\Vsh_\infty(\mathcal B_j^{k,\mathrm{main}}f)\|_\infty}{}{}}]{align}
 &\mathmakebox[6.2cm][l]{\hspace{-0.9cm}\|f\|_\infty,}\label{eq:global-vinf}
\end{empheq}
\begin{empheq}[left={\translatedendpointleft
 {\|\Vsh_2(\mathcal B_j^{k,\mathrm{main}}f)\|_2}{}{}}]{align}
 &\mathmakebox[6.2cm][l]{\hspace{-0.9cm}N_k^{1/2}\|f\|_2,}\label{eq:global-v2l2}
\end{empheq}
\begin{empheq}[left={\translatedendpointleft
 {\|\Vsh_2(\mathcal B_j^{k,\mathrm{main}}f)\|_4}
 {\varepsilon}{\empheqlbrace}}]{align}
 &\mathmakebox[6.2cm][l]{\mathmakebox[4.8cm][l]{N_k^{1/2}2^{j/4+\varepsilon(j+k)}\|f\|_4,}
 1\le j\le mk,}\label{eq:global-v2l4}
\\
 &\mathmakebox[6.2cm][l]{\mathmakebox[4.8cm][l]{N_k^{1/2}2^{mk/4+\varepsilon(j+k)}\|f\|_4,}
 j>mk,}\label{eq:translated-v2l4-high}
\end{empheq}
\begin{empheq}[left={\translatedendpointleft
 {\|\Vsh_4(\mathcal B_j^{k,\mathrm{main}}f)\|_4}
 {\varepsilon}{\empheqlbrace}}]{align}
 &\mathmakebox[6.2cm][l]{\mathmakebox[4.8cm][l]{N_k^{1/4}2^{\varepsilon(j+k)}\|f\|_4,}
 1\le j\le mk,}\label{eq:translated-v4l4-low}
\\
 &\mathmakebox[6.2cm][l]{\mathmakebox[4.8cm][l]{N_k^{1/4}2^{(mk-j)/4+\varepsilon(j+k)}\|f\|_4,}
 j>mk.}\label{eq:global-v4l4}
\end{empheq}
\endgroup
\end{lemma}
\begin{proof}
We first work on \(I=[1,2]\).

For the \(V_\infty L^\infty\) endpoint, the kernels have uniformly
bounded \(L^1\) norms. Thus
\[
 \|V_{\infty,I}(\mathcal B_j^{k,\mathrm{main}}f)\|_\infty
 \le 2\sup_{t\in I}\|B_{t,j}^{k,\mathrm{main}}f\|_\infty
 \lesssim\|f\|_\infty .
\]
For \(r=2,4\) and \(h=0,1\), put
\[
 S_{r,h}g=\left(\int_I
 |(t\partial_t)^hG_{t,j}^{x_1,k}g|^r\,\frac{\dd t}{t}\right)^{1/r}.
\]

For the \(V_2L^2\) endpoint, we apply Plancherel's theorem and use
\eqref{eq:display-060} and \eqref{eq:translated-amplitudes} to obtain
\[
 \|S_{2,0}g\|_2\lesssim\eta_0(x_1)2^{-j/2}\|g\|_2,\qquad
 \|S_{2,1}g\|_2\lesssim\eta_0(x_1)2^{j/2}N_k\|g\|_2 .
\]
By \eqref{eq:sobolev} and \eqref{eq:planar-reduction},
\[
 \|V_{2,I}(\mathcal B_j^{k,\mathrm{main}}f)\|_2
 \lesssim N_k^{1/2}\|f\|_2 .
\]

For the \(V_4L^4\) and \(V_2L^4\) endpoints, we first remove the
translation. We use the phase \(Q^0_{k,d}\) and the normalized amplitudes
\begin{equation}\label{eq:translated-normalization}
 c_{0,k,j}=2^{j/2}a_{t,j}^{k,d},\qquad
 c_{1,k,j}=2^{-j/2}N_k^{-1}b_{t,j}^{k,d}.
\end{equation}
Set \(u=t^{-m}\) and \(R_k(u,\xi')=R_{d,m}(u^{-1/m},\xi',\delta)\).
The expansion of \(Q^0_{k,d}\) after \eqref{eq:translated-phase} now reads
\begin{equation}\label{eq:translated-unshifted-phase}
 Q^0_{k,d}(y',u^{-1/m},\xi')=y'\cdot\xi'+E_d(\xi')
 +\delta'u q_{d,m}(\xi')+\delta'\delta R_k(u,\xi').
\end{equation}
By \eqref{eq:resonant-symbols} and \eqref{eq:translated-amplitudes},
\[
 c_{1,k,j}(t,2^j\eta)=
 i\left(\frac{t\partial_t Q^0_{k,d}(y',t,2^j\eta)}{2^jN_k}
 -d c_\varphi t^d\eta_3\right)c_{0,k,j}(t,2^j\eta)
 +\frac{t\partial_t c_{0,k,j}(t,2^j\eta)}{2^jN_k},
\]
so \(\sup_t\|\partial_\eta^\alpha[c_{\nu,k,j}(t,2^j\eta)]\|_\infty
\lesssim_\alpha 1\) for \(\nu=0,1\), as required in Corollary~\ref{cor:rescaled}.

\emph{High frequencies (\(j>mk\)).}
Since \(2^j\delta'>1\) and \(|du|\simeq dt/t\), Corollary~\ref{cor:rescaled}
with \(\varepsilon/2\) gives
\begin{equation}\label{eq:translated-high-4}
 \|\Qfull g\|_{\Lfour}
 \lesssim_\varepsilon 2^{\varepsilon j/2+mk/4}\|g\|_4 .
\end{equation}

\emph{Low frequencies (\(1\le j\le mk\)).}
For fixed \(t\), Plancherel gives
\begin{equation}\label{eq:translated-low-l2}
 \|\Qfull g\|_2\le\|c_{\nu,k,j}(t,\cdot)\|_\infty\|g\|_2
 \lesssim\|g\|_2 .
\end{equation}
To obtain the \(L^\infty\) bound, we divide the annulus into \(O(2^{j/2})\)
sectors of angular width \(2^{-j/2}\). On the sector centered at \(\omega\), write
\[
 \eta=r\omega+2^{-j/2}v\omega^\perp,\qquad
 P(\eta)=Q^0_{k,d}(0,t,\eta),\qquad r\simeq1,\quad |v|\lesssim1 .
\]
By homogeneity and Taylor's formula,
\[
 2^j\big[P(\eta)-\nabla P(\omega)\cdot\eta\big]
 =v^2\int_0^1(1-\theta)
 \partial_{\omega^\perp}^2P(r\omega+\theta 2^{-j/2}v\omega^\perp)\dd\theta .
\]
The right-hand side is uniformly bounded in \(C^4_{r,v}\).
The linear part of the phase only translates the kernel. After rescaling,
\eqref{eq:pure-multiplier} gives \(\|K_\omega\|_1\lesssim1\) for each sector. Hence
\begin{equation}\label{eq:translated-low-linfty}
 \|\Qfull g\|_\infty
 \le\sum_\omega\|K_\omega\|_1\|g\|_\infty
 \lesssim 2^{j/2}\|g\|_\infty .
\end{equation}
We interpolate between \eqref{eq:translated-low-l2} and \eqref{eq:translated-low-linfty}
and integrate in \(t\) to obtain
\begin{equation}\label{eq:translated-low-4}
 \|\Qfull g\|_{\Lfour}
 \lesssim 2^{j/4}\|g\|_4 .
\end{equation}
\needspace{8\baselineskip}
Restoring the translation in \eqref{eq:translated-phase}, we have
\begin{equation}\label{eq:translated-restore}
 \widetilde Q_{t,j}^{k,\nu}g(y_2,y_3)
 =Q_{t,j}^{k,\nu}g(y_2,y_3-c_\varphi N_kt^d).
\end{equation}
For each \(t\), this translation preserves the spatial \(L^4\) norm.
Thus \eqref{eq:translated-high-4} and \eqref{eq:translated-low-4} give
\begin{equation}\label{eq:translated-planar-input}
 \|\widetilde Q_{t,j}^{k,\nu}g\|_{\Lfour}
 =\|\Qfull g\|_{\Lfour}
 \lesssim_\varepsilon
 \begin{cases}
  2^{j/4}\|g\|_4,&1\le j\le mk,\\
  2^{\varepsilon j/2+mk/4}\|g\|_4,&j>mk .
 \end{cases}
\end{equation}
By \eqref{eq:translated-normalization},
\[
 T_{t,j}^{k,d}=2^{-j/2}\widetilde Q_{t,j}^{k,0},\qquad
 t\partial_t T_{t,j}^{k,d}=2^{j/2}N_k\widetilde Q_{t,j}^{k,1}.
\]
We apply the product rule to \(G_{t,j}^{x_1,k}\). For \(h=0,1\),
\eqref{eq:display-060} and \eqref{eq:translated-planar-input} give
\begin{equation}\label{eq:local-square-4}
 \|S_{4,h}g\|_4\lesssim_\varepsilon
 \eta_0(x_1)N_k^h 2^{(h-1/2)j}\|g\|_4
 \begin{cases}
  2^{j/4},&1\le j\le mk,\\
  2^{\varepsilon j/2+mk/4},&j>mk .
 \end{cases}
\end{equation}
For the \(V_4L^4\) endpoint, \eqref{eq:sobolev} gives
\[
 \|V_{4,I}(\mathcal G_j^{x_1,k}g)\|_4
 \lesssim\|S_{4,0}g\|_4^{3/4}\|S_{4,1}g\|_4^{1/4}.
\]
Thus \eqref{eq:planar-reduction} and \eqref{eq:local-square-4} yield
\begin{equation}\label{eq:local-v4}
 \|V_{4,I}(\mathcal B_j^{k,\mathrm{main}}f)\|_4
 \lesssim_\varepsilon N_k^{1/4}\|f\|_4
 \begin{cases}
  1,&1\le j\le mk,\\
  2^{\varepsilon j/2+(mk-j)/4},&j>mk .
 \end{cases}
\end{equation}
For the \(V_2L^4\) endpoint, H\"older's inequality on \(I\) gives
\(S_{2,h}g\le(\log 2)^{1/4}S_{4,h}g\). Hence
\[
 \|V_{2,I}(\mathcal G_j^{x_1,k}g)\|_4
 \lesssim\|S_{2,0}g\|_4^{1/2}\|S_{2,1}g\|_4^{1/2}
 \lesssim\|S_{4,0}g\|_4^{1/2}\|S_{4,1}g\|_4^{1/2}.
\]
Applying \eqref{eq:planar-reduction} and \eqref{eq:local-square-4} gives
\begin{equation}\label{eq:local-v2}
 \|V_{2,I}(\mathcal B_j^{k,\mathrm{main}}f)\|_4
 \lesssim_\varepsilon N_k^{1/2}\|f\|_4
 \begin{cases}
  2^{j/4},&1\le j\le mk,\\
  2^{\varepsilon j/2+mk/4},&j>mk .
 \end{cases}
\end{equation}

\emph{Globalization over dyadic time intervals.}
Let \(I_\ell=[2^\ell,2^{\ell+1}]\). The dilation identity
\[
 B_{2^\ell s,j}^{k,\mathrm{main}}
 =\mathcal D_{\ell,p}^{-1}B_{s,j}^{k,\mathrm{main}}\mathcal D_{\ell,p},
 \qquad \mathcal D_{\ell,p}f(y)=2^{\ell(a+1+d)/p}f(\delta_{2^\ell}y)
\]
gives the same bounds on every \(I_\ell\). On the support of the main
term, \(|t^d\xi_3|\simeq 2^j\). We can therefore choose a fixed smooth
annular cutoff \(\widetilde\beta\) such that
\[
 \wh{P_{\ell,j}f}(\xi)=\widetilde\beta(2^{d\ell-j}|\xi_3|)\wh f(\xi),
 \qquad B_{t,j}^{k,\mathrm{main}}=B_{t,j}^{k,\mathrm{main}}P_{\ell,j}
 \quad(t\in I_\ell).
\]
To sum over \(\ell\), we use the Littlewood--Paley inequality
\begin{equation}\label{eq:dyadic-LP}
 \left\|\left(\sum_\ell|P_{\ell,j}f|^2\right)^{1/2}\right\|_p
 \lesssim_p\|f\|_p,\qquad 1<p<\infty.
\end{equation}
Combining \eqref{eq:dyadic-LP} with \(\ell^2\hookrightarrow\ell^p\)
for \(p=2,4\) gives \eqref{eq:global-v2l2} and
\eqref{eq:translated-v4l4-low}--\eqref{eq:global-v4l4}.
For \eqref{eq:global-vinf}, we simply take the supremum over \(\ell\).

For the \(V_2L^4\) bounds \eqref{eq:global-v2l4}--\eqref{eq:translated-v2l4-high},
we need the square functions
\[
 S_hf=\left(\sum_\ell\int_{I_\ell}
 |(t\partial_t)^h B_{t,j}^{k,\mathrm{main}}P_{\ell,j}f|^2
 \frac{\dd t}{t}\right)^{1/2},\qquad h=0,1 .
\]
We apply the rescaled form of Lemma~\ref{lem:Nie-vector-multiplier} to
\(N_k^{-h}2^{(1/2-h)j}(t\partial_t)^h B_{t,j}^{k,\mathrm{main}}\).
Plancherel's theorem and \eqref{eq:local-square-4} give
\[
 A=C_\varepsilon 2^{\varepsilon j/2}\min\{2^{j/4},2^{mk/4}\}.
\]
We localize in \(\xi_1\) and integrate by parts on the normalized annulus
to get \(B\lesssim 2^{C(j+k)}\). Hence \(\log(2+B/A)\lesssim 1+j+k\).
By \eqref{eq:Nie-vec-conclusion} and \eqref{eq:dyadic-LP},
\begin{equation}\label{eq:global-square}
 \|S_hf\|_4\lesssim (1+j+k)A N_k^h 2^{(h-1/2)j}\|f\|_4 .
\end{equation}
Finally, we apply \eqref{eq:sobolev} on each \(I_\ell\) and use
Cauchy--Schwarz to sum over \(\ell\). This gives
\[
 \|\Vsh_2(\mathcal B_j^{k,\mathrm{main}}f)\|_4
 \lesssim\|S_0f\|_4^{1/2}\|S_1f\|_4^{1/2}
 \lesssim_\varepsilon N_k^{1/2}2^{\varepsilon(j+k)}\|f\|_4
 \begin{cases}
  2^{j/4},&1\le j\le mk,\\
  2^{mk/4},&j>mk ,
 \end{cases}
\]
since \((1+j+k)2^{\varepsilon j/2}\lesssim_\varepsilon
2^{\varepsilon(j+k)}\).
\end{proof}

\subsubsection{Interpolation and completion of the proof}
We interpolate the bounds in Lemma~\ref{lem:translated-global}.
For \(p_1\ge4\), let \(\rho=4/p_1\). Interpolating the \(V_\infty L^\infty\)
bound \eqref{eq:global-vinf} with the \(V_2L^4\) bounds
\eqref{eq:global-v2l4}--\eqref{eq:translated-v2l4-high} gives
\begin{equation}\label{eq:translated-interp-upper-edge}
 \|\Vsh_{p_1/2}(\mathcal B_j^{k,\mathrm{main}})\|_{p_1\to p_1}
 \lesssim N_k^{\rho/2}2^{\rho\varepsilon(j+k)}
 \begin{cases}
  2^{j\rho/4},&1\le j\le mk,\\
  2^{mk\rho/4},&j>mk.
 \end{cases}
\end{equation}
For \(2\le p_1\le4\), let \(\gamma=2-4/p_1\). We interpolate the same
\(V_2L^4\) bounds with the \(V_2L^2\) bound \eqref{eq:global-v2l2} to obtain
\begin{equation}\label{eq:translated-interp-lower-edge}
 \|\Vsh_2(\mathcal B_j^{k,\mathrm{main}})\|_{p_1\to p_1}
 \lesssim N_k^{1/2}2^{\gamma\varepsilon(j+k)}
 \begin{cases}
  2^{j\gamma/4},&1\le j\le mk,\\
  2^{mk\gamma/4},&j>mk.
 \end{cases}
\end{equation}

Fix \(p>d\) and \(\max\{p/2,Q_m(p)\}<q\le p\).
For \(p\ge4\) and \(q<p\), choose \(p_1\ge p\) and \(\theta\in(0,1)\) so that
\[
 \frac1p=\frac{1-\theta}{p_1}+\frac\theta4,\qquad
 \frac1q=\frac{2(1-\theta)}{p_1}+\frac\theta4.
\]
We now interpolate \eqref{eq:translated-interp-upper-edge} with the
\(V_4L^4\) bounds \eqref{eq:translated-v4l4-low}--\eqref{eq:global-v4l4} to obtain
\begin{equation}\label{eq:translated-interp-large-p}
 \|\Vsh_q(\mathcal B_j^{k,\mathrm{main}})\|_{p\to p}
 \lesssim N_k^{1/q}2^{\varepsilon(j+k)}
 \begin{cases}
  2^{j(1/q-1/p)},&1\le j\le mk,\\
  2^{mk/p}2^{j(1/q-2/p)},&j>mk.
 \end{cases}
\end{equation}
Here \(\theta=8/p-4/q\). When \(q=p\), we obtain the same estimate
by interpolating the \(V_4L^4\) bounds directly with \eqref{eq:global-vinf}.

If \(2<p<4\), choose \(2\le p_1<p\) and \(\theta\in(0,1)\) such that
\[
 \frac1p=\frac{1-\theta}{p_1}+\frac\theta4,\qquad
 \frac1q=\frac{1-\theta}{2}+\frac\theta4.
\]
Interpolating \eqref{eq:translated-interp-lower-edge} with
the same \(V_4L^4\) bounds gives
\begin{equation}\label{eq:translated-interp-small-p}
 \|\Vsh_q(\mathcal B_j^{k,\mathrm{main}})\|_{p\to p}
 \lesssim N_k^{1/q}2^{\varepsilon(j+k)}
 \begin{cases}
  2^{j(1/q-1/p)},&1\le j\le mk,\\
  2^{mk(1/2-1/p)}2^{j(1/q-1/2)},&j>mk.
 \end{cases}
\end{equation}
Here \(\theta=2-4/q\). To sum over \(j\), set \(\alpha=1/q-1/p\ge0\).
At \(j=mk\), both high-frequency factors equal \(2^{mk\alpha}\).
We can therefore write \eqref{eq:translated-interp-large-p} and
\eqref{eq:translated-interp-small-p} as
\begin{equation}\label{eq:translated-interp-ranges}
 \|\Vsh_q(\mathcal B_j^{k,\mathrm{main}})\|_{p\to p}\lesssim N_k^{1/q}2^{\varepsilon(j+k)}
 \begin{cases}
 2^{j\alpha}, & j\le mk,\\
 2^{mk\alpha}2^{-b(p,q)(j-mk)}, & j>mk,
 \end{cases}
\end{equation}
where
\begin{equation}
 b(p,q)=\begin{cases}
 \dfrac{2}{p}-\dfrac1q, & p\ge4,\\[3pt]
 \dfrac12-\dfrac1q, & 2<p<4 .
 \end{cases}\label{eq:display-078}
\end{equation}
In both cases \(b(p,q)>0\). Indeed, \eqref{eq:translated-region} gives
\(q>p/2\) and \(q>Q_m(p)>d\ge2\).

Choose \(0<\varepsilon<b(p,q)/2\) and split the sum at \(j=mk\). We have
\[
\begin{aligned}
 \sum_{1\le j\le mk}2^{j(\alpha+\varepsilon)}
 &\lesssim(1+k)2^{mk(\alpha+\varepsilon)},\\
 \sum_{j>mk}2^{\varepsilon j-b(p,q)(j-mk)}
 &=2^{\varepsilon mk}\sum_{\ell\ge1}2^{-[b(p,q)-\varepsilon]\ell}
 \lesssim2^{\varepsilon mk}.
\end{aligned}
\]
Substituting these bounds into \eqref{eq:translated-interp-ranges} gives
\begin{equation}\label{eq:translated-jsum}
 \sum_{j\ge1}\|\Vsh_q(\mathcal B_j^{k,\mathrm{main}})\|_{p\to p}
 \lesssim (1+k)N_k^{1/q}2^{mk(1/q-1/p)}2^{\varepsilon(m+1)k}.
\end{equation}
To sum over \(k\), set
\begin{equation}
 \mu=1-\frac dq-m\left(\frac1q-\frac1p\right)=1+\frac mp-\frac{d+m}{q}.\label{eq:display-079}
\end{equation}
Then
\[
 \mu>0\quad\Longleftrightarrow\quad
 q>Q_m(p)=\frac{p(d+m)}{p+m}.
\]
Multiplying \eqref{eq:translated-jsum} by \(2^{-k}\) and using \(N_k=2^{dk}\), we obtain
\[
 \sum_k2^{-k}\sum_{j\ge1}\|\Vsh_q(\mathcal B_j^{k,\mathrm{main}})\|_{p\to p}
 \lesssim\sum_k(1+k)2^{-k[\mu-\varepsilon(m+1)]}.
\]
Since \(\mu>0\), we can choose
\[
 0<\varepsilon<\min\left\{\frac{b(p,q)}2,\frac{\mu}{2(m+1)}\right\}
\]
so that the series converges. This proves \eqref{eq:principal}.
Together with \eqref{eq:display-047} and \eqref{eq:display-074}--\eqref{eq:display-075},
it gives \eqref{eq:B-one} for \(q\le p\). For \(q>p\), the conclusion follows
from the case \(q=p\) since \(V_q\le V_p\).

\proofsubsection{The proof of the necessary condition}\label{sec:shifted-res-nec}
We return to the original profile and cutoff. Assume that \(\eta\) is
real-valued and \(\eta(0,0)\ne0\). We show that \eqref{eq:B-one} implies
\[
 q\ge \max\{p/2,Q_m(p)\},\qquad Q_m(p)=\frac{p(d+m)}{p+m}.
\]
We may assume \(q<\infty\). As before, we use \(t^{a_2}\) as the time variable. Then
\begin{equation}\label{eq:SR-necessary-operator}
 B_tf(y)=\int_{\R^2}
 f\bigl(y_1-t^a x_1,\ y_2-tx_2,\
 y_3-t^d(1+x_2^d\varphi(x_2))\bigr)
 \eta(x_1,x_2)\dd x_1\dd x_2.
\end{equation}
Replacing \(\eta\) by \(-\eta\) if necessary, we may assume that
\[
 \eta(x_1,x_2)\ge c_\eta>0\qquad (|x_1|,|x_2|\le r_0)
\]
for some \(r_0>0\).

\begin{proof}[Proof of \(q\ge Q_m(p)\)]
Following \cite[Section~4.2]{Nie2026}, we choose a test function supported
on thin curved strips. By \eqref{eq:finite-type},
\begin{equation}\label{eq:SR-necessary-flat}
 \varphi(x_2)=c+O(|x_2|^m),\qquad c=\varphi(0)\ne0 .
\end{equation}

For \(0<\delta\ll1\), put \(h=\delta^{d+m}\) and
\begin{equation}\label{eq:SR-necessary-output}
 E_\delta=\{y:|y_1|\le r_0/16,\ |y_2|\le\delta^{m+1},\
 2\le y_3\le2.1\},\qquad |E_\delta|\simeq\delta^{m+1}.
\end{equation}
Choose \(\chi_1,\chi_2\in C_c^\infty(\R)\) with
\[
 \mathbf1_{[-r_0/8,r_0/8]}\le\chi_1\le\mathbf1_{(-r_0/4,r_0/4)},
 \qquad
 \mathbf1_{[-2,-1/2]}\le\chi_2\le\mathbf1_{(-4,-1/4)} .
\]
Let \(z\) denote the argument of \(f\) in \eqref{eq:SR-necessary-operator}.
For \(y\in E_\delta\) and \(1\le t\le2\),
\[
 \chi_1(z_1)\chi_2(z_2/\delta)\ne0
 \quad\Longrightarrow\quad
 |x_1|\le5r_0/16,\quad x_2\simeq\delta,\quad \eta(x_1,x_2)\ge c_\eta .
\]
On this set, \eqref{eq:SR-necessary-flat} and the mean value theorem give
\begin{align}
 z_3+c(-z_2)^d-(y_3-t^d)
 &=t^dx_2^d(c-\varphi(x_2))
   +c\big[(tx_2-y_2)^d-(tx_2)^d\big],
 \label{eq:SR-necessary-identity}\\
 |z_3+c(-z_2)^d-(y_3-t^d)|
 &\lesssim \delta^{d+m}+\delta^{d-1}|y_2|\lesssim h .
 \label{eq:SR-necessary-error}
\end{align}
Fix \(K\) so that the error in \eqref{eq:SR-necessary-error} is at most \(Kh\).
Choose \(\chi_3\in C_c^\infty(\R)\) with
\(\mathbf1_{[-K,K]}\le\chi_3\le\mathbf1_{(-2K,2K)}\).
For \(L>6K\), put
\begin{equation}\label{eq:SR-necessary-count}
 a_n=nLh,\qquad \mathcal N_\delta=\{n\in\Z:1/4\le a_n\le3/4\},
 \qquad \#\mathcal N_\delta\simeq h^{-1}.
\end{equation}
We place one strip at each height \(a_n\) and define
\begin{equation}\label{eq:SR-necessary-test}
 f_\delta(z)=\chi_1(z_1)\chi_2(z_2/\delta)
 \sum_{n\in\mathcal N_\delta}
 \chi_3\left(\frac{z_3+c(-z_2)^d-a_n}{h}\right).
\end{equation}
Since \(a_{n+1}-a_n=Lh>4Kh\), the strips are disjoint
(Figure~\ref{fig:necessary-condition-bands}). Each has volume \(O(\delta h)\). Hence
\begin{equation}\label{eq:SR-necessary-input}
 \|f_\delta\|_p^p\lesssim\delta h\,\#\mathcal N_\delta\lesssim\delta .
\end{equation}

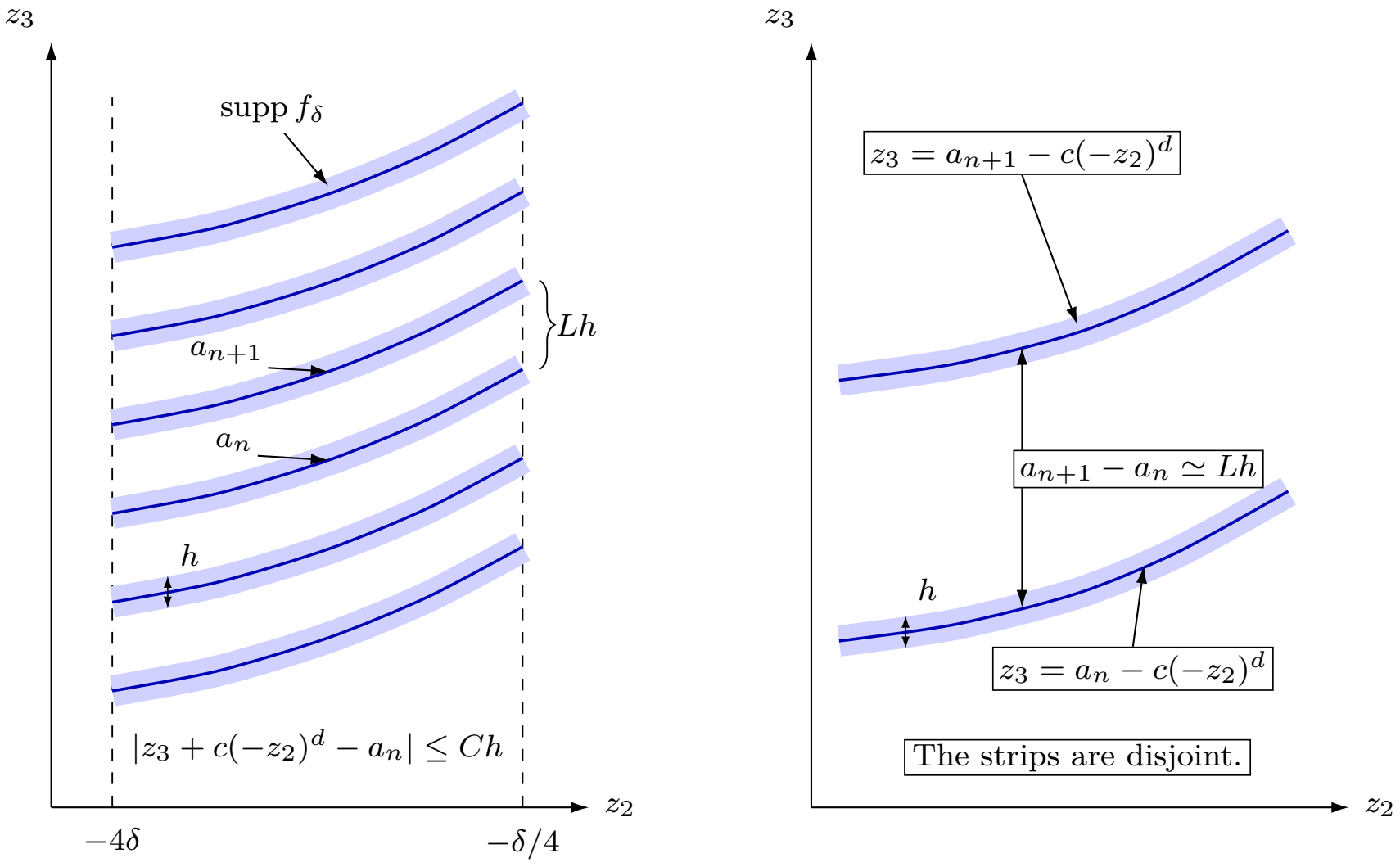
\begin{figure}[htbp]
\centering
\begin{subfigure}[t]{0.354\textwidth}
\centering
\resizebox{\linewidth}{!}{%
\begin{tikzpicture}[x=1cm,y=1cm,font=\fontsize{8}{9.6}\selectfont,
  >={Latex[length=1.6mm,width=1.0mm]},
  thinmark/.style={line width=0.35pt,
    <->,>={Latex[length=1.1mm,width=0.75mm]}},
  tag/.style={draw,line width=0.35pt,fill=white,
    inner xsep=1.5pt,inner ysep=1pt}]
\draw[->,line width=0.45pt] (0.7,0.7) -- (5.55,0.7) node[right] {$z_2$};
\draw[->,line width=0.45pt] (0.7,0.7) -- (0.7,7.6) node[above left] {$z_3$};
\draw[dashed] (1.25,0.7) -- (1.25,7.1);
\draw[dashed] (4.95,0.7) -- (4.95,7.1);
\foreach \b in {1.75,2.55,3.35,4.15,4.95,5.75} {
  \draw[line width=8pt,blue!18,line cap=butt]
    plot[smooth] coordinates {(1.25,\b) (2.2,\b+0.18) (3.2,\b+0.48) (4.1,\b+0.85) (4.95,\b+1.30)};
  \draw[line width=0.75pt,blue!70!black]
    plot[smooth] coordinates {(1.25,\b) (2.2,\b+0.18) (3.2,\b+0.48) (4.1,\b+0.85) (4.95,\b+1.30)};
}
\node at (2.7,7.0) {$\mathrm{supp}\,f_\delta$};
\draw[->,line width=0.45pt] (2.8,6.78) -- (3.2,6.3);
\node[inner sep=1pt] (an) at (2.35,3.99) {$a_n$};
\draw[->,line width=0.45pt] (an.south east) -- (3.2,3.83);
\node[inner sep=1pt] (anext) at (2.28,4.80) {$a_{n+1}$};
\draw[->,line width=0.45pt] (anext.south east) -- (3.2,4.63);
\draw[thinmark] (1.75,2.49) -- (1.75,2.79);
\node[right,inner sep=1pt] at (1.82,2.98) {$h$};
\draw[decorate,decoration={brace,amplitude=4pt}]
  (5.1,5.45) -- (5.1,4.65)
  node[midway,right=4pt,inner sep=0pt] {$Lh$};
\node[below] at (1.25,0.65) {$-4\delta$};
\node[below] at (4.95,0.65) {$-\delta/4$};
\node[inner sep=0pt] at (3.1,1.25) {$|z_3+c(-z_2)^d-a_n|\le Ch$};
\pgfresetboundingbox
\path[use as bounding box] (0,-0.05) rectangle (6.15,8.2);
\end{tikzpicture}%
}
\caption{Support of \(f_\delta\).}
\end{subfigure}
\hspace{0.024\textwidth}
\begin{subfigure}[t]{0.354\textwidth}
\centering
\resizebox{\linewidth}{!}{%
\begin{tikzpicture}[x=1cm,y=1cm,font=\fontsize{8}{9.6}\selectfont,
  >={Latex[length=1.6mm,width=1.0mm]},
  thinmark/.style={line width=0.35pt,
    <->,>={Latex[length=1.1mm,width=0.75mm]}},
  tag/.style={draw,line width=0.35pt,fill=white,
    inner xsep=1.5pt,inner ysep=1pt}]
\draw[->,line width=0.45pt] (0.7,0.7) -- (5.55,0.7) node[right] {$z_2$};
\draw[->,line width=0.45pt] (0.7,0.7) -- (0.7,7.6) node[above left] {$z_3$};
\foreach \b in {2.20,4.55} {
  \draw[line width=8pt,blue!18,line cap=butt]
    plot[smooth] coordinates {(0.95,\b) (2.0,\b+0.15) (3.1,\b+0.43) (4.0,\b+0.80) (5.0,\b+1.35)};
  \draw[line width=0.75pt,blue!70!black]
    plot[smooth] coordinates {(0.95,\b) (2.0,\b+0.15) (3.1,\b+0.43) (4.0,\b+0.80) (5.0,\b+1.35)};
}
\node[tag] (lab1) at (2.6,6.6)
  {$z_3=a_{n+1}-c(-z_2)^d$};
\draw[->,line width=0.45pt] (lab1.south) -- (3.1,5.05);
\node[tag] (lab2) at (3.6,1.95)
  {$z_3=a_n-c(-z_2)^d$};
\draw[->,line width=0.45pt] (lab2.north) -- (3.7,2.88);
\draw[<->,line width=0.4pt] (2.6,2.50) -- (2.6,4.85);
\node[tag] at (3.65,3.75)
  {$a_{n+1}-a_n\simeq Lh$};
\draw[thinmark] (1.55,2.13) -- (1.55,2.43);
\node[right,inner sep=1pt] at (1.62,2.67) {$h$};
\node[tag,inner xsep=2pt] at (3.1,1.15)
  {The strips are disjoint.};
\pgfresetboundingbox
\path[use as bounding box] (0,-0.05) rectangle (6.15,8.2);
\end{tikzpicture}%
}
\caption{Two adjacent strips.}
\end{subfigure}

\caption{Support of \(f_\delta\) in the \((z_2,z_3)\)-plane.
The strips have thickness \(O(h)\) and their centers are \(Lh\) apart.
The \(z_1\)-coordinate lies in a fixed compact interval.}
\label{fig:necessary-condition-bands}
\end{figure}

Fix \(y\in E_\delta\). For consecutive indices \(n,n+1\in\mathcal N_\delta\), set
\[
 t_n=(y_3-a_n)^{1/d},\qquad
 s_n=\left(y_3-\frac{a_n+a_{n+1}}2\right)^{1/d},
 \qquad 1<t_{n+1}<s_n<t_n<2 .
\]
\needspace{8\baselineskip}
At \(t=t_n\),
\[
 |x_1|\le\frac{r_0}{32\cdot2^a},\quad
 \frac{5\delta}{8}\le x_2\le\frac{3\delta}{4}
 \quad\Longrightarrow\quad
 |z_1|<r_0/8,\quad -2\le z_2/\delta\le-1/2 .
\]
On this rectangle the first two cutoffs equal one. Since \(y_3-t_n^d=a_n\),
\eqref{eq:SR-necessary-error} gives \(f_\delta(z)=1\). Thus
\begin{equation}\label{eq:SR-necessary-high}
 B_{t_n}f_\delta(y)\ge
 c_\eta\int_{|x_1|\le r_0/(32\cdot2^a)}
 \int_{5\delta/8}^{3\delta/4}\dd x_2\dd x_1\gtrsim\delta .
\end{equation}
At \(t=s_n\), the height \(y_3-s_n^d\) lies halfway between \(a_n\) and
\(a_{n+1}\). For each \(\ell\in\mathcal N_\delta\),
\[
 |z_3+c(-z_2)^d-a_\ell|
 \ge\left|\frac{a_n+a_{n+1}}2-a_\ell\right|-Kh
 \ge (L/2-K)h>2Kh
\]
whenever \(\chi_1(z_1)\chi_2(z_2/\delta)\ne0\). Thus every term in
\eqref{eq:SR-necessary-test} vanishes, and
\begin{equation}\label{eq:SR-necessary-zero}
 B_{s_n}f_\delta(y)=0 .
\end{equation}
Each pair \(s_n,t_n\) gives a change of size \(\gtrsim\delta\).
Summing over these pairs, we obtain for \(y\in E_\delta\),
\[
 V_q(\mathcal B f_\delta)(y)\gtrsim
 \delta(\#\mathcal N_\delta)^{1/q}
 \simeq\delta^{1-(d+m)/q}.
\]

Taking the \(L^p\) norm on \(E_\delta\) and using \eqref{eq:B-one},
\eqref{eq:SR-necessary-output} and \eqref{eq:SR-necessary-input}, we get
\[
 \delta^{1-(d+m)/q}\delta^{(m+1)/p}
 \lesssim\|V_q(\mathcal B f_\delta)\|_p
 \lesssim\|f_\delta\|_p\lesssim\delta^{1/p}.
\]
Letting \(\delta\to0\) gives
\[
 1+\frac mp-\frac{d+m}{q}\ge0
 \quad\Longleftrightarrow\quad
 q\ge Q_m(p)=\frac{p(d+m)}{p+m} .\qedhere
\]
\end{proof}

\needspace{6\baselineskip}
\begin{proof}[Proof of \(q\ge p/2\)]
We choose a test function for which the average at the origin oscillates
in \(t\). Fix \(t_0\in(1,2)\) and set
\[
 H(s)=1+s^d\varphi(s),\qquad \Gamma(t,s)=(ts,t^dH(s)).
\]
A direct computation gives
\[
 \det(\partial_s\Gamma,\partial_t\Gamma)
 =t^d\bigl(dH(s)-sH'(s)\bigr)
 =t^d\bigl(d-s^{d+1}\varphi'(s)\bigr).
\]
The determinant is \(dt_0^d\ne0\) at \((t_0,0)\). By the inverse function
theorem, \(\Gamma\) has a smooth inverse on the image \(W\) of some
neighborhood \(J_0\times(-r,r)\subset(1,2)\times(-r_0,r_0)\).
The first component \(\tau\) of this inverse satisfies
\[
 \tau(\Gamma(t,s))=t,\qquad (t,s)\in J_0\times(-r,r).
\]

Choose \(0\le\chi\in C_c^\infty(\R^3)\) equal to one near
\((0,0,-t_0^d)\) and supported in
\[
 \bigl\{z:\ |z_1|<r_0,\ |z_2|<r,\ (-z_2,-z_3)\in W\bigr\}.
\]
For \(\lambda\ge1\), define
\[
 f_\lambda(z)=\chi(z)\cos\bigl(\lambda\tau(-z_2,-z_3)\bigr),
\]
and set \(f_\lambda=0\) outside the support of \(\chi\).
Then \(\|f_\lambda\|_p\le\|\chi\|_p\).

For \(t\in J_0\), the support of \(\chi(-t^a x_1,-\Gamma(t,x_2))\)
lies in \(|x_1|<r_0\), \(|x_2|<r\), since \(t>1\) and \(a>0\).
There \(\eta\ge c_\eta\) and \(\tau(\Gamma(t,x_2))=t\).
We can therefore take the cosine outside the integral in
\eqref{eq:SR-necessary-operator} and obtain
\[
 \begin{aligned}
 B_t f_\lambda(0)&=A(t)\cos(\lambda t),\\
 A(t)&=\int_{\R^2}\chi(-t^a x_1,-\Gamma(t,x_2))
                 \eta(x_1,x_2)\dd x_1\dd x_2.
 \end{aligned}
\]
The integrand defining \(A(t)\) is nonnegative, and \(\chi=1\) near
\((0,0,-t_0^d)\). Thus \(A(t_0)>0\). By continuity, \(A(t)\ge c_0>0\)
on a fixed interval \(J\Subset J_0\) about \(t_0\).

For large \(\lambda\), there are \(\simeq\lambda\) times
\(t_\ell=\ell\pi/\lambda\) in \(J\). The values
\(B_{t_\ell}f_\lambda(0)=(-1)^\ell A(t_\ell)\) alternate in sign, so
\[
 |B_{t_{\ell+1}}f_\lambda(0)-B_{t_\ell}f_\lambda(0)|
 = A(t_{\ell+1})+A(t_\ell)\ge2c_0.
\]

The phase depends only on \(z_2,z_3\), so
\[
 \|\partial_{z_1}f_\lambda\|_\infty\lesssim1,\qquad
 \|\nabla_{(z_2,z_3)}f_\lambda\|_\infty\lesssim\lambda .
\]
We apply the mean value theorem to \(f_\lambda\) in
\eqref{eq:SR-necessary-operator} and integrate against \(|\eta|\) to obtain
\[
 |B_t f_\lambda(y)-B_t f_\lambda(0)|
 \lesssim |y_1|+\lambda|(y_2,y_3)|,\qquad t\in J.
\]
Choose a sufficiently small fixed \(c_*>0\) and set
\[
 E_\lambda=\bigl\{y:\ |y_1|\le c_*,\
                        |(y_2,y_3)|\le c_*/\lambda\bigr\}.
\]
For \(y\in E_\lambda\), each average differs from its value at the origin
by at most \(c_0/2\). The triangle inequality now gives
\[
 |B_{t_{\ell+1}}f_\lambda(y)-B_{t_\ell}f_\lambda(y)|\ge c_0,
 \qquad y\in E_\lambda .
\]
Hence \(V_{q,J}(\mathcal B f_\lambda)\gtrsim\lambda^{1/q}\)
on \(E_\lambda\), where \(|E_\lambda|\simeq\lambda^{-2}\).

If \eqref{eq:B-one} holds, then
\[
 \lambda^{1/q-2/p}
 \lesssim \|V_{q,J}(\mathcal B f_\lambda)\|_{L^p(\R^3)}
 \le \|V_q(\mathcal B f_\lambda)\|_{L^p(\R^3)}
 \lesssim \|f_\lambda\|_{L^p(\R^3)}\lesssim1.
\]
Letting \(\lambda\to\infty\), we obtain \(1/q-2/p\le0\), or \(q\ge p/2\).
\end{proof}

\section{Proof of Theorem~\texorpdfstring{\ref{thm:resonant}}{1.2}}\label{sec:resonant-proof}

\proofsubsection{The proof of the sufficient condition}\label{sec:res-suff}
As in Section~\ref{sec:shifted-res-suff}, set \(a=a_1/a_2\). We now consider \(\mathcal B=\mathcal B^{(0)}\), where
\begin{equation}\label{eq:unshifted-B}
 B_t f(y)=\int_{\R^2}
 f\bigl(y_1-t^a x_1,y_2-tx_2,y_3-t^d x_2^d\varphi(x_2)\bigr)
 \eta_1(x_1)\eta_2(x_2)\dd x_1\dd x_2 .
\end{equation}

Lemma~\ref{lem:long} controls the long variation. The translation factor in
\eqref{eq:res-low-block}--\eqref{eq:display-073} is now absent, so
Lemma~\ref{lem:short} applies to the low-frequency term and the remainder
in \eqref{eq:display-053}. It remains to prove
\begin{equation}\label{eq:unshifted-principal}
 \sum_{k\ge k_0}2^{-k}\sum_{j\ge1}
 \|\Vsh_q(\mathcal B_j^{k,\mathrm{main}})\|_{p\to p}<\infty,
 \qquad p>2,\quad \max\{2,p/2\}<q\le p .
\end{equation}

For \(t\in I=[1,2]\), the planar operator in \eqref{eq:translated-reduction} is
\[
 T_{t,j}^{k,d}g(y')=\frac1{(2\pi)^2}\int_{\R^2}
 e^{iQ^0_{k,d}(y',t,\xi')}a_{t,j}^{k,d}(\xi')\wh g(\xi')\dd\xi',
\]
where
\begin{equation}\label{eq:unshifted-amplitudes}
\begin{aligned}
 Q^0_{k,d}(y',t,\xi')&=y'\cdot\xi'-t^d\xi_3\widetilde\Phi(s,\delta),
 \qquad s=-\frac{\xi_2}{t^{d-1}\xi_3},\\
 a_{t,j}^{k,d}(\xi')&=\frac{\chi_d(s)A_{k,d}(\tdeltat\xi')}{(1+|\tdeltat\xi'|)^{1/2}}
 \beta(2^{-j}|\tdeltat\xi'|),\\
 b_{t,j}^{k,d}(\xi')&=i(t\partial_t Q^0_{k,d})a_{t,j}^{k,d}+t\partial_t a_{t,j}^{k,d}.
\end{aligned}
\end{equation}
By \eqref{eq:critical-expansion}, \(|t\partial_t Q^0_{k,d}|\lesssim 2^{j-mk}\).
Thus the amplitudes of \(T_{t,j}^{k,d}\) and \(t\partial_t T_{t,j}^{k,d}\) satisfy
\begin{equation}\label{eq:unshifted-symbols}
 |a_{t,j}^{k,d}|\lesssim 2^{-j/2},\qquad
 |b_{t,j}^{k,d}|\lesssim 2^{-j/2}+2^{j/2-mk}.
\end{equation}
The same bounds hold after applying \(2^{j|\alpha|}\partial_{\xi'}^\alpha\) to the amplitudes.

\begin{lemma}[Global endpoint bounds]\label{lem:unshifted-global}
For \(j\ge1\), \(k\ge k_0\) and every \(\varepsilon>0\),
\begin{align}
 \|\Vsh_\infty(\mathcal B_j^{k,\mathrm{main}}f)\|_\infty
 &\lesssim \|f\|_\infty,\label{eq:unshifted-vinf}\\
 \|\Vsh_2(\mathcal B_j^{k,\mathrm{main}}f)\|_2
 &\lesssim (2^{-j/2}+2^{-mk/2})\|f\|_2,\label{eq:unshifted-v2l2}\\
 \|\Vsh_2(\mathcal B_j^{k,\mathrm{main}}f)\|_4
 &\lesssim_\varepsilon
 \begin{cases}
  2^{-j/4+\varepsilon(j+k)}\|f\|_4,&1\le j\le mk,\\
  2^{\varepsilon j-mk/4}\|f\|_4,&j>mk,
 \end{cases}\label{eq:unshifted-v2l4}\\
 \|\Vsh_4(\mathcal B_j^{k,\mathrm{main}}f)\|_4
 &\lesssim_\varepsilon
 \begin{cases}
  2^{-j/4}\|f\|_4,&1\le j\le mk,\\
  2^{(-1/4+\varepsilon)j}\|f\|_4,&j>mk .
 \end{cases}\label{eq:unshifted-v4l4}
\end{align}
\end{lemma}
\begin{proof}
We first work on \(I=[1,2]\). The \(L^1\) bound for the kernel gives
\eqref{eq:unshifted-vinf}. For \eqref{eq:unshifted-v2l2}, we use Plancherel's
theorem, \eqref{eq:unshifted-symbols} and \eqref{eq:sobolev}.

For \(V_4L^4\), we use the amplitude bounds \eqref{eq:unshifted-symbols}
in both frequency ranges. We apply \eqref{eq:translated-low-4} for \(j\le mk\)
and Corollary~\ref{cor:rescaled} for \(j>mk\). Then \eqref{eq:sobolev} and
\eqref{eq:planar-reduction} give \eqref{eq:unshifted-v4l4} on \(I\).

For \(V_2L^4\), the embedding \(L^4(I,\dd t/t)\hookrightarrow L^2(I,\dd t/t)\)
and \eqref{eq:sobolev} give
\[
 \|V_{2,I}(\mathcal B_j^{k,\mathrm{main}}f)\|_4
 \lesssim_\varepsilon
 \begin{cases}
  2^{-j/4}\|f\|_4,&1\le j\le mk,\\
  2^{\varepsilon j/2-mk/4}\|f\|_4,&j>mk .
 \end{cases}
\]
We pass to all dyadic time intervals as in Lemma~\ref{lem:translated-global}.
For \eqref{eq:unshifted-v2l4}, we absorb the factor \(1+j+k\) in \eqref{eq:global-square}
into \(2^{\varepsilon(j+k)}\) for \(j\le mk\) and into \(2^{\varepsilon j/2}\) for \(j>mk\).
\end{proof}

We interpolate \eqref{eq:unshifted-v2l4} with \eqref{eq:unshifted-vinf}
for \(p_1\ge4\) and with \eqref{eq:unshifted-v2l2} for \(2\le p_1\le4\).
In both cases,
\[
 \|\Vsh_{q_1}(\mathcal B_j^{k,\mathrm{main}})\|_{p_1\to p_1}
 \lesssim_\varepsilon 2^{\varepsilon(j+k)},\qquad q_1=\max\{2,p_1/2\}.
\]
We interpolate once more, as in \eqref{eq:translated-interp-ranges}.
Giving weight \(4b(p,q)\) to \eqref{eq:unshifted-v4l4}, we obtain
\[
 \|\Vsh_q(\mathcal B_j^{k,\mathrm{main}})\|_{p\to p}
 \lesssim_\varepsilon 2^{\varepsilon(j+k)-jb(p,q)},\qquad
 b(p,q)=\min\{1/2,2/p\}-1/q>0 .
\]
Choose \(0<\varepsilon<b(p,q)\). Summing first over \(j\) and then over \(k\), we get
\begin{equation}\label{eq:unshifted-sum}
 \sum_{k\ge k_0}2^{-k}\sum_{j\ge1}\|\Vsh_q(\mathcal B_j^{k,\mathrm{main}})\|_{p\to p}
 \lesssim_\varepsilon
 \sum_{k\ge k_0}2^{-(1-\varepsilon)k}\sum_{j\ge1}2^{-j[b(p,q)-\varepsilon]}<\infty .
\end{equation}
This proves \eqref{eq:B-zero} for \(q\le p\). The case \(q>p\) follows from \(V_q\le V_p\).

\proofsubsection{The proof of the necessary condition}\label{sec:res-nec}
\begin{proof}[Proof of \(q\ge p/2\)]
Assume \eqref{eq:B-zero}, \(\eta\ge0\) and \(\eta(0,0)>0\).
We first reduce the estimate to the plane. Following \cite[Section~4.2]{Nie2026}, set
\[
 \Gamma_0(t,s)=(ts,t^ds^d\varphi(s)),\qquad
 \eta_*(s)=\int_\R\eta(x_1,s)\dd x_1,\qquad
 C_t g(y')=\int_\R g(y'-\Gamma_0(t,s))\eta_*(s)\dd s .
\]
Let \(\mathcal C=\{C_t\}_{t\in I}\). Take \(f(z)=\chi(z_1)g(z')\), where
\(\chi\in C_c^\infty(\R)\) satisfies \(\chi(y_1-t^a x_1)=1\) for \(|y_1|\le1\),
\(t\in I\) and \((x_1,s)\in\supp\eta\). Then \(B_t f(y)=C_t g(y')\) on this strip, so
\[
 2^{1/p}\|V_{q,I}(\mathcal C g)\|_{L^p(\R^2)}
 \le\|V_q(\mathcal B f)\|_{L^p(\R^3)}\lesssim\|g\|_{L^p(\R^2)} .
\]

Fix \(t_0\in(1,2)\). By \eqref{eq:finite-type}, we can choose \(s_0>0\)
small enough that \(\eta_*(s_0)>0\) and \(\varphi'(s_0)\ne0\).
Let \(\psi\) be the local inverse of \(\varphi\) near \(s_0\). Then
\[
 z'=\Gamma_0(t,s)\quad\Longrightarrow\quad
 \frac{z_3}{z_2^d}=\varphi(s),\qquad
 \tau(z'):=\frac{z_2}{\psi(z_3/z_2^d)}=t .
\]
Choose a nonnegative smooth cutoff \(\chi_0\) supported near
\(-\Gamma_0(t_0,s_0)\) and equal to one in a smaller neighborhood. Set
\[
 g_\lambda(z')=\chi_0(z')\cos(\lambda\tau(-z')),\qquad
 \|g_\lambda\|_p\lesssim1,\quad \|\nabla g_\lambda\|_\infty\lesssim\lambda .
\]
For \(t\) near \(t_0\), the cutoff forces \(ts\) to be close to \(t_0s_0\).
Thus \(s\) is near \(s_0\) and \(\tau(\Gamma_0(t,s))=t\).
There are \(\simeq\lambda\) times \(t_\ell=\ell\pi/\lambda\) in a fixed
small interval about \(t_0\). At these times,
\[
 C_{t_\ell}g_\lambda(0)=(-1)^\ell
 \underbrace{\int_\R\chi_0(-\Gamma_0(t_\ell,s))\eta_*(s)\dd s}_{\displaystyle\ge c_0>0}.
\]
The gradient bound gives, for \(|y'|\le c/\lambda\) with \(c\) small,
\[
 |C_t g_\lambda(y')-C_t g_\lambda(0)|
 \le C\lambda|y'|\le Cc\le c_0/2 .
\]
Thus the averages still alternate in sign on a disk of area
\(\simeq\lambda^{-2}\). There \(V_{q,I}(\mathcal C g_\lambda)\gtrsim c_0\lambda^{1/q}\), so
\[
 \lambda^{1/q}\lambda^{-2/p}
 \lesssim\|V_{q,I}(\mathcal C g_\lambda)\|_{L^p(\R^2)}
 \lesssim\|g_\lambda\|_p\lesssim1 .
\]
Letting \(\lambda\to\infty\) gives \(q\ge p/2\).
\end{proof}

\section{Proof of Theorem~\texorpdfstring{\ref{thm:nonresonant-shifted}}{1.3}}\label{sec:shifted-proof}
We normalize \(a_1=1\) and reduce to a product cutoff as in
Section~\ref{sec:shifted-res-suff}. Write \(\mathcal A=\mathcal A^{(1)}\), where
\begin{equation}\label{eq:nr-family}
 A_t f(y)=\int_{\R^2} f\bigl(y_1-tx_1,y_2-t^{a_2}x_2,
 y_3-t^{a_3}[1+x_2^d\Phi(x_1,x_2)]\bigr)
 \eta_1(x_1)\eta_2(x_2)\dd x_1\dd x_2 .
\end{equation}
Write \(A_1f=f*\sigma\). Since \(\partial_{x_2}^d(x_2^d\Phi)(0,0)=d!\Phi(0,0)\ne0\),
we use van der Corput's lemma when \(|\xi_3|\gtrsim|\xi|\) and integrate by
parts elsewhere. This gives \(|\wh\sigma(\xi)|\lesssim(1+|\xi|)^{-1/d}\).
By Lemma~\ref{lem:long}, \(\|\Vdy_q(\mathcal A f)\|_p\lesssim\|f\|_p\)
for \(1<p<\infty\) and \(q>2\).

For the short variation, set \(\delta=2^{-k}\) and \(N_k=2^{dk}\).
The change of variables in \eqref{eq:res-conjugation} gives
\begin{equation}\label{eq:nonres-block}
\begin{aligned}
 A_t^k f(y)&=\int_{\R^2} f\bigl(y_1-tx_1,y_2-t^{a_2}x_2,
 y_3-t^{a_3}[N_k+F_{k,x_1}(x_2)]\bigr)\\
 &\hspace{3em}\times\eta_1(x_1)\eta_2(\delta x_2)\rho(x_2)\dd x_1\dd x_2,
 \qquad F_{k,x_1}(x_2)=x_2^d\Phi(x_1,\delta x_2).
\end{aligned}
\end{equation}
Put \(\tdeltat\xi'=(t^{a_2}\xi_2,t^{a_3}\xi_3)\) and
\(s=-t^{a_2-a_3}\xi_2/\xi_3\). On each sign branch \(|\partial_{x_2}^2 F_{k,x_1}(x_2)|\simeq1\).
Let
\[
 \partial_{x_2}F_{k,x_1}(\psi_k(x_1,s))=s,\qquad
 G_k(x_1,s)=F_{k,x_1}(\psi_k(x_1,s))-s\psi_k(x_1,s).
\]
Applying stationary phase in \(x_2\), we obtain \eqref{eq:display-053}
with phase \(-t^{a_3}\xi_3G_k(x_1,s)\). The bounds in
\eqref{eq:resonant-symbols} still hold after differentiation in \(x_1\).
We can therefore integrate by parts in \(x_1\) to obtain
\eqref{eq:display-074}--\eqref{eq:display-075} for the low-frequency term and the remainder.

For \(t\in I=[1,2]\), set \(z=tx_1\). The reduction in \eqref{eq:translated-reduction}
now gives the weight \(t^{-1}\eta_1(z/t)\) and the planar operator
\[
 T_{t,j}^{k,z}g(y')=\frac1{(2\pi)^2}\int_{\R^2}
 e^{i[Q_{k,z}(y',t,\xi')-N_kt^{a_3}\xi_3]}a_{k,j,z}(t,\xi')\wh g(\xi')\dd\xi',
\]
where
\begin{equation}\label{eq:nrphase}
\begin{aligned}
 Q_{k,z}(y',t,\xi')&=y'\cdot\xi'-t^{a_3}\xi_3G_k(z/t,s),\\
 a_{k,j,z}(t,\xi')&=
 \frac{\chi_k(z/t,s)A_{k,z/t}(\tdeltat\xi')}{(1+|\tdeltat\xi'|)^{1/2}}
       \beta(2^{-j}|\tdeltat\xi'|),\\
 b_{k,j,z}(t,\xi')&=t\partial_t a_{k,j,z}
 +i(t\partial_t Q_{k,z}-a_3N_kt^{a_3}\xi_3)a_{k,j,z}.
\end{aligned}
\end{equation}
The amplitudes of \(T_{t,j}^{k,z}\) and \(t\partial_t T_{t,j}^{k,z}\) satisfy
\begin{equation}\label{eq:nr-symbols}
 |a_{k,j,z}|\lesssim 2^{-j/2},\qquad |b_{k,j,z}|\lesssim 2^{j/2}N_k.
\end{equation}
The same bounds hold after applying \(2^{j|\alpha|}\partial_{\xi'}^\alpha\) to the amplitudes.

\begin{lemma}[Global endpoint bounds]\label{lem:nr-global}
For \(j\ge1\), \(k\ge k_0\) and every \(\varepsilon>0\),
\begin{align}
 \|\Vsh_\infty(\mathcal A_j^{k,\mathrm{main}}f)\|_\infty
 &\lesssim\|f\|_\infty,\label{eq:nr-vinf}\\
 \|\Vsh_2(\mathcal A_j^{k,\mathrm{main}}f)\|_2
 &\lesssim N_k^{1/2}\|f\|_2,\label{eq:nr-v2l2}\\
 \|\Vsh_2(\mathcal A_j^{k,\mathrm{main}}f)\|_4
 &\lesssim_\varepsilon (1+k)N_k^{1/2}2^{\varepsilon j}\|f\|_4,\label{eq:nr-v2l4}\\
 \|\Vsh_4(\mathcal A_j^{k,\mathrm{main}}f)\|_4
 &\lesssim_\varepsilon N_k^{1/4}2^{(-1/4+\varepsilon)j}\|f\|_4.\label{eq:nr-v4l4}
\end{align}
\end{lemma}
\Needspace{10\baselineskip}
\begin{proof}
On \(I=[1,2]\), the \(L^1\) bound for the kernel gives \eqref{eq:nr-vinf}.
For \eqref{eq:nr-v2l2}, we use Plancherel's theorem, \eqref{eq:nr-symbols}
and \eqref{eq:sobolev}.

For \(V_4L^4\) and \(V_2L^4\), we remove the translation as in
\eqref{eq:translated-restore}. We check the two cinematic curvature
conditions for \(Q_{k,z}\) with \(z\) fixed.

\textbf{(i) Non-degeneracy condition.}
\(\partial_{y'}\partial_{\xi'}Q_{k,z}=I_2\), so
\(\rank\partial^2_{(y',t)\xi'}Q_{k,z}=2\).

\textbf{(ii) Cone condition.}
Differentiating \eqref{eq:nrphase} at fixed \(z\) gives
\begin{equation}\label{eq:nrcone}
 \partial_{\xi_2}^2(t\partial_t Q_{k,z})
 =\left(\frac{da_2-a_3}{d-1}+O(|z|+\delta)\right)
 \frac{t^{2a_2-a_3}}{\xi_3 \partial_{x_2}^2 F_{k,z/t}(\psi_k(z/t,s))}.
\end{equation}
Since \(a_3\ne da_2\), the absolute value of this derivative is comparable
to \(|\xi'|^{-1}\) for small \(|z|+\delta\). Homogeneity then gives
\(\rank\partial_{\xi'}^2(t\partial_t Q_{k,z})=1\).

We now follow the proof of Lemma~\ref{lem:translated-global}, applying
Lemma~\ref{lem:GLMX} for all \(j\ge1\). Using \eqref{eq:nr-symbols} as in
\eqref{eq:local-square-4}--\eqref{eq:local-v2}, we obtain
\[
 \|V_{r,I}(\mathcal A_j^{k,\mathrm{main}}f)\|_4
 \lesssim_\varepsilon N_k^{1/r}2^{(1/r-1/2+\varepsilon/2)j}\|f\|_4,
 \qquad r=2,4 .
\]
For \(r=2\), we used \(L^4(I,\dd t/t)\hookrightarrow L^2(I,\dd t/t)\).
On \(I_\ell\), the frequency support satisfies \(|\xi_3|\simeq2^{j-a_3\ell}\).
We sum over \(\ell\) as in Lemma~\ref{lem:translated-global}, using
\(1+j+k\lesssim_\varepsilon(1+k)2^{\varepsilon j/2}\) in \eqref{eq:global-square}.
\end{proof}

For \(\max\{d,p/2\}<q\le p\), interpolating as in Section~\ref{sec:res-suff} gives
\[
 \|\Vsh_q(\mathcal A_j^{k,\mathrm{main}})\|_{p\to p}
 \lesssim_\varepsilon(1+k)N_k^{1/q}2^{-j[b(p,q)-\varepsilon]} .
\]
Choose \(0<\varepsilon<b(p,q)\). Since \(N_k=2^{dk}\) and \(q>d\), we obtain
\begin{equation}\label{eq:nrinterp}
 \sum_{k\ge k_0}2^{-k}\sum_{j\ge1}\|\Vsh_q(\mathcal A_j^{k,\mathrm{main}})\|_{p\to p}
 \lesssim_\varepsilon
 \sum_{k\ge k_0}(1+k)2^{-k(1-d/q)}
 \sum_{j\ge1}2^{-j[b(p,q)-\varepsilon]}<\infty .
\end{equation}
This proves \eqref{eq:A-one} for \(q\le p\). For \(q>p\), we use \(V_q\le V_p\).

\section{Proof of Theorem~\texorpdfstring{\ref{thm:nonresonant}}{1.4}}\label{sec:nonresonant-proof}
As in Section~\ref{sec:shifted-proof}, we normalize \(a_1=1\). Write \(\mathcal A=\mathcal A^{(0)}\), where
\begin{equation}\label{eq:origin-family}
 A_t f(y)=\int_{\R^2} f\bigl(y_1-tx_1,y_2-t^{a_2}x_2,
 y_3-t^{a_3}x_2^d\Phi(x_1,x_2)\bigr)
 \eta_1(x_1)\eta_2(x_2)\dd x_1\dd x_2 .
\end{equation}
We use \eqref{eq:nonres-block} without the translation \(N_k\).
Lemma~\ref{lem:long} controls the long variation, and Lemma~\ref{lem:short}
controls the low-frequency term and the remainder from stationary phase.
It remains to prove
\begin{equation}\label{eq:origin-basic}
 \sum_{k\ge k_0}2^{-k}\sum_{j\ge1}
 \|\Vsh_q(\mathcal A_j^{k,\mathrm{main}})\|_{p\to p}<\infty,
 \qquad p>2,\quad \max\{2,p/2\}<q\le p .
\end{equation}

For \(t\in I=[1,2]\) and \(z=tx_1\), the main term reduces to the planar operator
\[
 T_{t,j}^{k,z}g(y')=\frac1{(2\pi)^2}\int_{\R^2}
 e^{iQ_{k,z}(y',t,\xi')}a_{k,j,z}(t,\xi')\wh g(\xi')\dd\xi',
\]
with \(Q_{k,z}\) and \(a_{k,j,z}\) as in \eqref{eq:nrphase}.
Since \(|t\partial_t Q_{k,z}|\lesssim 2^j\), the amplitude of
\(t\partial_t T_{t,j}^{k,z}\) satisfies
\begin{equation}\label{eq:origin-symbols}
 b_{k,j,z}=t\partial_t a_{k,j,z}+i(t\partial_t Q_{k,z})a_{k,j,z},
 \qquad |a_{k,j,z}|\lesssim 2^{-j/2},\quad |b_{k,j,z}|\lesssim 2^{j/2}.
\end{equation}

\begin{lemma}[Global endpoint bounds]\label{lem:origin-global}
For \(j\ge1\), \(k\ge k_0\) and every \(\varepsilon>0\),
\begin{align}
 \|\Vsh_\infty(\mathcal A_j^{k,\mathrm{main}}f)\|_\infty
 &\lesssim\|f\|_\infty,\label{eq:origin-vinf}\\
 \|\Vsh_2(\mathcal A_j^{k,\mathrm{main}}f)\|_2
 &\lesssim\|f\|_2,\label{eq:origin-v2l2}\\
 \|\Vsh_2(\mathcal A_j^{k,\mathrm{main}}f)\|_4
 &\lesssim_\varepsilon 2^{\varepsilon j}\|f\|_4,\label{eq:origin-v2l4}\\
 \|\Vsh_4(\mathcal A_j^{k,\mathrm{main}}f)\|_4
 &\lesssim_\varepsilon 2^{(-1/4+\varepsilon)j}\|f\|_4.\label{eq:origin-v4l4}
\end{align}
\end{lemma}
\begin{proof}
Removing the translation leaves the curvature bound \eqref{eq:nrcone} unchanged.
By \eqref{eq:origin-symbols}, the proof of Lemma~\ref{lem:nr-global} now
gives the same estimates without the factors \(N_k^{1/r}\).
The normalized symbol bounds are uniform in \(k\), so the logarithmic
factor in \eqref{eq:global-square} is \(O(1+j)\). We absorb it into
\(2^{\varepsilon j/2}\) in \eqref{eq:origin-v2l4}.
\end{proof}

Choose \(0<\varepsilon<b(p,q)\). Interpolating as in Section~\ref{sec:res-suff}
and summing over \(j\), we obtain
\begin{equation}\label{eq:origin-sum}
 \sup_{k\ge k_0}\sum_{j\ge1}\|\Vsh_q(\mathcal A_j^{k,\mathrm{main}})\|_{p\to p}
 \lesssim_\varepsilon\sum_{j\ge1}2^{-j[b(p,q)-\varepsilon]}<\infty .
\end{equation}
The bound is uniform in \(k\). Multiplying by \(2^{-k}\) and summing over
\(k\ge k_0\) proves \eqref{eq:origin-basic}. This gives \eqref{eq:A-zero}
for \(q\le p\), and the case \(q>p\) follows from \(V_q\le V_p\).

\endgroup
\appendix
\section{Local smoothing and sharpness}\label{app:translated-hf}
\subsection{Proof of Theorem~\texorpdfstring{\ref{thm:pure}}{1.5}}\label{app:model-phase}
\emph{Spatial rescaling.}
In \eqref{eq:pure-op}, set \(x=\delta' X\) and \(\zeta=\delta'\xi\),
leaving \(t\in I\) unchanged. Since \(q\) is homogeneous of degree one,
\[
 x\cdot\xi+t\delta'q(\xi)
 =X\cdot\zeta+t\delta'q(\zeta/\delta')
 =X\cdot\zeta+tq(\zeta)=:\Phi(X,t,\zeta).
\]
For \(f_{\delta'}(X)=f(\delta'X)\), we have
\[
 \wh{f_{\delta'}}(\zeta)=(\delta')^{-2}\wh f(\zeta/\delta'),
 \qquad \|f_{\delta'}\|_4=(\delta')^{-1/2}\|f\|_4 .
\]
Thus \(\dd\xi=(\delta')^{-2}\dd\zeta\) gives
\[
\begin{aligned}
 T_N^{\delta'}f(\delta'X,t)
 &=\frac{1}{(2\pi)^2}\int_{\R^2}e^{i\Phi(X,t,\zeta)}
 b\!\left(t,\frac{\zeta}{N\delta'}\right)\wh{f_{\delta'}}(\zeta)\dd\zeta\\
 &=T_{N\delta'}^1 f_{\delta'}(X,t).
\end{aligned}
\]
It therefore suffices to prove \eqref{eq:pure} for \(\delta'=1\) at any
frequency \(N>1\). We write \(x,\xi\) for \(X,\zeta\) below.

\emph{Reduction to a fixed interval.}
Choose \(\chi\in C_c^\infty\) equal to one on the frequency support
of \(b\) and supported in a slightly larger patch with the same
curvature bound. Put
\begin{equation}\label{eq:pure-propagator}
 S_N(t)f(x)=\frac1{(2\pi)^2}\int_{\R^2}
 e^{i\Phi(x,t,\xi)}\chi(\xi/N)\wh f(\xi)\dd\xi .
\end{equation}
Since \(b\chi=b\),
\begin{equation}\label{eq:pure-factor}
 T_N^1f(\cdot,t)=b(t,D/N)S_N(t)f .
\end{equation}
Integration by parts with \((1-\Delta_\eta)^2\) and Young's inequality give
\begin{equation}\label{eq:pure-multiplier}
 \sup_{N,t}\|b(t,D/N)\|_{L^4\to L^4}
 \le \sup_{N,t}\|\check b(t,\cdot)\|_1
 \lesssim\sup_{N,t}\sum_{|\alpha|\le4}
 \|\partial_\eta^\alpha b(t,\cdot)\|_1<\infty .
\end{equation}
By \eqref{eq:pure-factor}--\eqref{eq:pure-multiplier}, it suffices to
estimate \(S_N(t)\) on \(I=[1,2]\). For use in Appendix~\ref{app:full-phase},
we prove the estimate on \([0,2]\).
\begin{equation}\label{eq:fixed-smoothing}
 \int_0^2\|S_N(t)f\|_4^4\dd t
 \lesssim_\varepsilon N^{4\varepsilon}\|f\|_4^4 .
\end{equation}

\emph{Cinematic curvature.}
For \(z=(x,t)\) and \(\eta=\xi/N\), the cone and its unit normal are
\[
 \partial_z\Phi(z,\eta)=(\eta,q(\eta)),\qquad
 G(\eta_0)=\frac{(-\nabla q(\eta_0),1)}{\sqrt{1+|\nabla q(\eta_0)|^2}} .
\]
Euler's identity gives \(D^2q(\eta)\eta=0\). Since \(D^2q\ne0\)
on the compact patch, its rank is one and its nonzero eigenvalue is
bounded away from zero. Together with
\begin{equation}\label{eq:pure-curvature}
 \partial^2_{x\eta}\Phi=I_2,\qquad
 \left.D_\eta^2\langle\partial_z\Phi(z,\eta),G(\eta_0)\rangle
 \right|_{\eta=\eta_0}
 =\frac{D^2q(\eta_0)}{\sqrt{1+|\nabla q(\eta_0)|^2}},
\end{equation}
this verifies both cinematic curvature conditions uniformly.

\emph{Local smoothing.}
Fix a unit square \(B_0\). Choose \(\psi\in C_c^\infty(\R^2)\) and
\(\rho\in C_c^\infty(\R)\) with \(\psi=1\) on \(B_0\) and \(\rho=1\)
on \([0,2]\). Keeping the phase in \eqref{eq:pure-propagator}, set
\begin{equation}\label{eq:pure-local-symbol}
\begin{aligned}
 F_N f(x,t)&=\psi(x)\rho(t)S_N(t)f(x)\\
 &=\frac1{(2\pi)^2}\int_{\R^2}e^{i[x\cdot\xi+t q(\xi)]}
 \psi(x)\rho(t)\chi(\xi/N)\wh f(\xi)\dd\xi .
\end{aligned}
\end{equation}
Thus \(F_N f=S_N(t)f\) on \(B_0\times[0,2]\), and the amplitude is
uniformly in \(S^0\) with fixed compact support in \((x,t)\).
For \([1,2]\) apply Lemma~\ref{lem:GLMX} directly to \(F_N f(x,t)\).
For \([0,1]\) apply it to \(F_N f(x,t-1)\) on \(1\le t\le2\).
The phase changes by \(-q(\xi)\), so its spacetime gradient and
\eqref{eq:pure-curvature} are unchanged. Hence
\begin{equation}\label{eq:pure-local}
\begin{aligned}
 \int_0^2\|S_N(t)f\|_{L^4(B_0)}^4\dd t
 &\le \int_0^2\|F_N f(\cdot,t)\|_4^4\dd t\\
 &=\int_1^2\Big(\|F_N f(\cdot,t)\|_4^4
             +\|F_N f(\cdot,t-1)\|_4^4\Big)\dd t\\
 &\lesssim_\varepsilon N^{4\varepsilon}\|f\|_4^4 .
\end{aligned}
\end{equation}

\emph{Spatial localization.}
Since \(S_N(t)\) commutes with translations, \eqref{eq:pure-local}
holds on every translate \(B\) of \(B_0\) with the same constant.
Tile \(\R^2\) by such squares with disjoint interiors. For a large
fixed concentric dilate \(B^*\) of \(B\), write
\[
 S_N(t)f=S_N(t)(f\mathbf1_{B^*})+S_N(t)(f\mathbf1_{(B^*)^c}).
\]
For the first term, \eqref{eq:pure-local} and bounded overlap give
\begin{equation}\label{eq:pure-near}
 \sum_B\int_0^2\|S_N(t)(f\mathbf1_{B^*})\|_{L^4(B)}^4\dd t
 \lesssim_\varepsilon N^{4\varepsilon}\sum_B\|f\mathbf1_{B^*}\|_4^4
 \lesssim_\varepsilon N^{4\varepsilon}\|f\|_4^4 .
\end{equation}
For \(x\in B\), \(y\notin B^*\) and \(w=x-y\), we have
\(|w|\ge C_0>4\sup_{\supp\chi}|\nabla q|\), so
\(|w+t\nabla q(\eta)|\ge |w|/2\). Integration by parts gives, for \(L>2\),
\begin{equation}\label{eq:pure-tail}
 |L_{N,t}(w)|=\frac{N^2}{(2\pi)^2}
 \left|\int e^{iN\Phi(w,t,\eta)}\chi(\eta)\dd\eta\right|
 \lesssim_L N^{2-L}|w|^{-L},\qquad |w|\ge C_0 .
\end{equation}
For the second term, let \(J(w)=\mathbf1_{\{|w|\ge C_0\}}|w|^{-L}\).
Since \(N\ge1\), \eqref{eq:pure-tail} gives
\[
 |S_N(t)(f\mathbf1_{(B^*)^c})(x)|
 \lesssim (J*|f|)(x),\qquad x\in B,\quad 0\le t\le2 .
\]
As \(J\in L^1(\R^2)\), disjointness and Young's inequality yield
\begin{equation}\label{eq:pure-far}
 \sum_B\int_0^2\|S_N(t)(f\mathbf1_{(B^*)^c})\|_{L^4(B)}^4\dd t
 \lesssim\|J*|f|\|_4^4\lesssim\|f\|_4^4 .
\end{equation}
Using \(|a+b|^4\le8(|a|^4+|b|^4)\) and
\eqref{eq:pure-near}--\eqref{eq:pure-far}, we obtain
\[
\begin{aligned}
 \int_0^2\|S_N(t)f\|_4^4\dd t
 &=\sum_B\int_0^2\|S_N(t)f\|_{L^4(B)}^4\dd t\\
 &\le 8\sum_B\int_0^2\Big(
 \|S_N(t)(f\mathbf1_{B^*})\|_{L^4(B)}^4
 +\|S_N(t)(f\mathbf1_{(B^*)^c})\|_{L^4(B)}^4\Big)\dd t\\
 &\lesssim_\varepsilon (N^{4\varepsilon}+1)\|f\|_4^4
 \lesssim_\varepsilon N^{4\varepsilon}\|f\|_4^4 .
\end{aligned}
\]
This proves \eqref{eq:fixed-smoothing}. Applying the bound for \(T_N^1\)
at frequency \(N\delta'\), we obtain
\[
\begin{aligned}
 \|T_N^{\delta'}f\|_{L^4(\R^2\times I)}
 &=(\delta')^{1/2}\|T_{N\delta'}^1 f_{\delta'}\|_{L^4(\R^2\times I)}\\
 &\lesssim_\varepsilon(\delta')^{1/2}(N\delta')^\varepsilon\|f_{\delta'}\|_4\\
 &=(\delta')^{1/2}(\delta')^{-1/2}(N\delta')^\varepsilon\|f\|_4
 =(N\delta')^\varepsilon\|f\|_4 .
\end{aligned}
\]
\emph{Sharpness.}
Choose a smooth cutoff \(b\) supported in the patch with
\(b(\eta_0)=1\). For a nonzero Schwartz function \(f\), set
\(f_R(x)=e^{iNx\cdot\eta_0}f(x/R)\).
Substituting \(\xi=N\eta_0+\zeta/R\) in \eqref{eq:pure-op} and applying
dominated convergence gives
\[
 \lim_{R\to\infty}|T_N^{\delta'}f_R(Rx,t)|=|f(x)|.
\]
Since \(|I|=1\), Fatou's lemma yields
\[
 \liminf_{R\to\infty}
 \frac{\|T_N^{\delta'}f_R\|_{L^4(\R^2\times I)}}{\|f_R\|_4}\ge1
 \qquad (N\delta'>1).
\]
Letting \(N\delta'\to\infty\) rules out any power decay in \(N\delta'\).
Fixing \(N\delta'=2\) and letting \(\delta'\to0\) rules out any
additional gain \((\delta')^\alpha\) with \(\alpha>0\).

\subsection{Proof of Corollary~\texorpdfstring{\ref{cor:rescaled}}{1.6}}\label{app:full-phase}
By \eqref{eq:cor-explicit}, the phase of \(Q^{k,\nu}_{u^{-1/m},j}\) is
\[
 Q^0_{k,d}(y',u^{-1/m},\xi')
 =y'\cdot\xi'+E_d(\xi')+\delta'u q_{d,m}(\xi')
   +\delta'\delta R_k(u,\xi') .
\]

\emph{Estimate without the remainder.}
Choose \(\chi\) as in Appendix~\ref{app:model-phase}, equal to one
on the normalized amplitude support. For \(u\in\R\), define
\begin{equation}\label{eq:a2-unperturbed}
 S_j^0(u)g(y')=\frac1{(2\pi)^2}\int_{\R^2}
 e^{i[y'\cdot\xi'+E_d(\xi')+\delta'u q_{d,m}(\xi')]}
 \chi(2^{-j}\xi')\wh g(\xi')\dd\xi' .
\end{equation}
The spatial rescaling in Appendix~\ref{app:model-phase} would introduce
the factor \((\delta')^{-1}\) in front of \(E_d\). We rescale only time
by setting \(v=\delta'u\). Then
\[
 S_j^0(v/\delta')g(y')=\frac1{(2\pi)^2}\int_{\R^2}
 e^{i[y'\cdot\xi'+E_d(\xi')+v q_{d,m}(\xi')]}
 \chi(2^{-j}\xi')\wh g(\xi')\dd\xi' .
\]
Compared with \eqref{eq:pure-propagator} at \(N=2^j\), the phase has
only the extra term \(E_d(\xi')\). It leaves the spacetime gradient
\((\xi',q_{d,m}(\xi'))\) unchanged, so \eqref{eq:pure-curvature} still
holds. Since \(\nabla E_d\) is bounded on the patch, \eqref{eq:pure-tail}
holds after increasing \(C_0\). The proof of \eqref{eq:fixed-smoothing}
with \(\varepsilon/2\) in place of \(\varepsilon\) now gives
\[
 \int_0^2\|S_j^0(v/\delta')g\|_4^4\dd v
 \lesssim_\varepsilon (2^j)^{4(\varepsilon/2)}\|g\|_4^4
 =2^{2\varepsilon j}\|g\|_4^4 .
\]
Fix \(J_m\subset I_+\subset(0,2)\). Since \(\dd u=(\delta')^{-1}\dd v\)
and \(\delta'I_+\subset[0,2]\), we obtain
\[
\begin{aligned}
 \int_{I_+}\|S_j^0(u)g\|_4^4\dd u
 &=\frac{1}{\delta'}\int_{\delta'I_+}\|S_j^0(v/\delta')g\|_4^4\dd v\\
 &\le\frac{1}{\delta'}\int_0^2\|S_j^0(v/\delta')g\|_4^4\dd v
 \lesssim_\varepsilon\frac{2^{2\varepsilon j}}{\delta'}\|g\|_4^4 .
\end{aligned}
\]
Taking fourth roots yields
\begin{equation}\label{eq:a2-model}
 \|S_j^0(u)g\|_{L^4(\R^2\times I_+)}
 \lesssim_\varepsilon 2^{\varepsilon j/2}(\delta')^{-1/4}\|g\|_4 .
\end{equation}

\emph{Case \(mk<j\le(m+1)k\).}
Set \(M=2^j\delta'\) and \(\eta=2^{-j}\xi'\).
Since \(M\delta=2^{j-(m+1)k}\le1\), the factor \(e^{iM\delta R_k(u,\eta)}\)
has uniformly bounded \(\eta\)-derivatives, so \eqref{eq:pure-multiplier}
and \eqref{eq:a2-model} give
\[
 \|Q^{k,\nu}_{u^{-1/m},j}g\|_{L^4(\R^2\times J_m)}
 \lesssim\|S_j^0(u)g\|_{L^4(\R^2\times J_m)}
 \lesssim_\varepsilon 2^{\varepsilon j/2}(\delta')^{-1/4}\|g\|_4 .
\]

\emph{Case \(j>(m+1)k\).}
Here \(M\delta>1\). With \(X=2^j y'\), \(T=Mu\) and
\(P(u,\eta)=u q_{d,m}(\eta)+\delta R_k(u,\eta)\), define
\begin{equation}\label{eq:a2-F}
\begin{aligned}
 F(X,T)&=\frac1{(2\pi)^2}\int e^{i[X\cdot\eta+MP(T/M,\eta)]}
                  \chi(\eta)\wh H(\eta)\dd\eta ,\\
 \wh H(\eta)&=2^{2j}e^{i2^j E_d(\eta)}\widetilde\chi(\eta)\wh g(2^j\eta),
 \qquad \widetilde\chi=1\ \text{on }\supp\chi .
\end{aligned}
\end{equation}
By \eqref{eq:pure-multiplier},
\(\|Q^{k,\nu}_{u^{-1/m},j}g\|_4\lesssim 2^{-j/2}\|F(\cdot,Mu)\|_4\).
Omitting \(\delta R_k\) gives \(F^0(X,T)=(S_j^0(u)g)(2^{-j}X)\).

\emph{Sector decomposition.}
On each \(M^{-1/2}\)-sector \(\theta\) centered at \(\omega_\theta\),
homogeneity and Taylor's formula give
\[
 M\delta R_k(u,\eta)-B_\theta(T)\cdot\eta=O\big(M\delta(M^{-1/2})^2\big)
 =O(\delta),
\]
where \(B_\theta(T)=M\delta\nabla_\eta R_k(u,\omega_\theta)\).
The same bound holds for derivatives in rescaled sector coordinates.
Fourier inversion gives
\begin{equation}\label{eq:a2-cap}
\begin{aligned}
 F_\theta(X,T)&=(K_{\theta,T}*_X F_\theta^0)(X+B_\theta(T),T),\\
 |K_{\theta,T}(Y)|&\lesssim_L M^{-1/2}
 (1+|Y\cdot\omega_\theta|+M^{-1/2}|Y\cdot\omega_\theta^\perp|)^{-L}.
\end{aligned}
\end{equation}

For \(\theta\subset\tau\) with \(\tau\) of dyadic width
\(M^{-1/2}\le s\le1\), define \(B_\tau\) similarly.
Since \(D_\eta^2R_k(u,\omega_\tau)\omega_\tau=0\),
\[
 |(B_\theta-B_\tau)\cdot\omega_\tau|\lesssim M\delta s^2,\qquad
 |(B_\theta-B_\tau)\cdot\omega_\tau^\perp|\lesssim M\delta s .
\]
The relative shifts and kernel widths fit the \(Ms^2\times Ms\) rectangles \(V\)
tiling the plane along these axes, since \(\delta<1\),
\(1+s\sqrt M\lesssim Ms^2\) and \(\sqrt M\le Ms\).
Following \cite[(2.6), (2.10)]{GLMX2023}, set
\[
 U=\{(X,T):T\in MI_+,\ X+T\nabla q_{d,m}(\omega_\tau)+B_\tau(T)\in V\},
 \qquad |U|\simeq M^3s^3 .
\]
After translating by \(B_\tau\), apply Cauchy--Schwarz in \eqref{eq:a2-cap}.
The rapid kernel decay absorbs the \(O(2^{2\ell})\) overlap of the
dilates \(2^\ell V\), \(\ell\ge0\), giving
\[
 \sum_V\frac1{|U|}\left(\int_U\sum_{\theta\subset\tau}|F_\theta|^2\right)^2
 \lesssim\int_{\R^2\times MI_+}
 \left(\sum_{\theta\subset\tau}|F_\theta^0|^2\right)^2 .
\]
Summing over \(\tau,s\) and applying \cite[(A.2)]{GLMX2023} at fixed \(T\) yields
\begin{equation}\label{eq:a2-energy}
\begin{aligned}
 \mathcal E(F)&:=\sum_{s,\tau,V}\frac1{|U|}
 \left(\int_U\sum_{\theta\subset\tau}|F_\theta|^2\right)^2\\
 &\lesssim\log(2+M)\int_{\R^2\times MI_+}
 \left(\sum_\theta|F_\theta^0|^2\right)^2
 \lesssim_\varepsilon M^\varepsilon\|F^0\|_{L^4(\R^2\times MI_+)}^4 .
\end{aligned}
\end{equation}

\emph{Local energy estimate.}
The mixed spatial Hessian in \eqref{eq:a2-F} is \(I_2\), and
\(D_\eta^2P_u=D^2q_{d,m}+O(\delta)\) has rank one with uniform curvature.
Cover \(\R^2\times MJ_m\) by boundedly overlapping blocks \(B\) of side
\(\rho M\) with \(2B\subset\R^2\times MI_+\), \(\rho\ll1\). After translation and similarity, take the
centers to be \((0,Mu_0)\) and \((0,1)\). With derivatives evaluated
there, normalize as in \cite[Section~2.2]{GLMX2023} by
\[
 Y\mapsto Y-M\nabla_\eta P,\quad
 X\mapsto X+(T-Mu_0)\nabla_\eta P_u,\quad
 T\mapsto (T-Mu_0)\operatorname{tr}(D_\eta^2P_u).
\]
Write \(F[h]\) for \eqref{eq:a2-F} with input \(h\), and let
\(\mathcal E_B(h)\) be the local energy in \eqref{eq:a2-energy}
with \(F_\theta\) replaced by \(\psi_B F_\theta[h]\), where
\(\mathbf1_B\le\psi_B\le\mathbf1_{2B}\) is smooth.
Restrict \(H\) to the ball of radius \(M/2\) about the translated
input center and denote the restriction by \(H_B\).
By \cite[Theorem~2.4]{GLMX2023}, for any \(D>0\),
\[
 \|F[H_B]\|_{L^4(B)}^4
 \lesssim_{\varepsilon,D} M^\varepsilon\mathcal E_B(H_B)
 +M^{-D-2}\|H_B\|_2^4 .
\]
Since \(H_B=H-(H-H_B)\), the triangle inequality for \(\mathcal E_B^{1/4}\) gives
\[
 \mathcal E_B(H_B)\le 8\big(\mathcal E_B(H)+\mathcal E_B(H-H_B)\big).
\]
The envelope coordinate \(X+M\nabla_\eta P(T/M,\omega_\tau)\) changes
only by translation and similarity. Each local cell thus meets \(O(1)\)
comparable global cells. By bounded overlap and H\"older's inequality,
\[
 \sum_B\mathcal E_B(H)\lesssim\mathcal E(F),\qquad
 \sum_B\|H_B\|_2^4\lesssim M^2\sum_B\|H_B\|_4^4\lesssim M^2\|H\|_4^4 .
\]

For \(Y\in\supp(H-H_B)\) and \((X,T)\in 2B\), the phase gradient
in \(\eta\) has size \(\gtrsim M+|X-Y|\). Integration by parts bounds
the full and sector kernels by \(w_n(X-Y)\),
where \(w_n(Z)=C_n M^{n/2}(M+|Z|)^{-n}\).
With \(O(\sqrt M)\) sectors and \(|MI_+|\lesssim M\), Cauchy--Schwarz
on each cell and Young's inequality give, for \(n\) large,
\[
\begin{aligned}
 \sum_B\big(\|F[H-H_B]\|_{L^4(B)}^4+\mathcal E_B(H-H_B)\big)
 &\lesssim M^2\log(2+M)\|w_n*|H|\|_4^4\\
 &\lesssim_{\varepsilon,D} M^{-D-\varepsilon}\|H\|_4^4 ,
\end{aligned}
\]
since \(\|w_n\|_1\lesssim_n M^{2-n/2}\).
Summing over \(B\) with \(F=F[H_B]+F[H-H_B]\) gives
\begin{equation}\label{eq:a2-global}
 \|F\|_{L^4(\R^2\times MJ_m)}^4
 \lesssim_{\varepsilon,D} M^\varepsilon\mathcal E(F)+M^{-D}\|H\|_4^4 .
\end{equation}

\emph{Return to the original variables.}
By \eqref{eq:pure-multiplier},
\(\|H\|_4\lesssim 2^{4j}\|g(2^{-j}\cdot)\|_4=2^{9j/2}\|g\|_4\).
Since \(\mathrm dX\dd T=2^{2j}M\dd y'\dd u\),
\eqref{eq:a2-energy}--\eqref{eq:a2-global} give
\[
\begin{aligned}
 \|Q^{k,\nu}_{u^{-1/m},j}g\|_{L^4(\R^2\times J_m)}^4
 &\lesssim_{\varepsilon,D} M^{2\varepsilon}
 \|S_j^0(u)g\|_{L^4(\R^2\times I_+)}^4
 +2^{16j}M^{-D-1}\|g\|_4^4\\
 &\lesssim_\varepsilon 2^{4\varepsilon j}(\delta')^{-1}\|g\|_4^4 .
\end{aligned}
\]
The last line follows from \eqref{eq:a2-model} and \(2^{j/(m+1)}<M\le2^j\) with \(D>16(m+1)\).
Taking fourth roots yields the desired estimate~\eqref{eq:cor-intro}.

\emph{Sharpness.}
To show that the loss \((\delta')^{-1/4}\) in \eqref{eq:cor-intro}
is sharp, we use the full phase
\[
 Q^0_{k,d}(y',u^{-1/m},\xi')
 =y'\cdot\xi'+E_d(\xi')+\delta'u q_{d,m}(\xi')
   +\delta'\delta R_k(u,\xi').
\]

Write \(\eta=2^{-j}\xi'=(\eta_2,\eta_3)\).
On the positive branch, choose fixed nonzero cutoffs
\(a,b\in C_c^\infty((0,\infty))\) localizing \(-\eta_2/\eta_3\) and
\(\eta_3\), respectively, to small intervals about \(1\).
Since \(E_d(2^j\eta)=2^jE_d(\eta)\), we cancel \(E_d(\xi')\) by taking
\[
 \wh g_{j,k}(2^j\eta)
 =e^{-i2^j E_d(\eta)}a(-\eta_2/\eta_3)b(\eta_3).
\]
For either \(\nu\), take \(c_{\nu,k,j}(u^{-1/m},2^j\eta)=\psi(u)\chi(\eta)\),
where \(0\ne\psi\in C_c^\infty(\operatorname{int}J_m)\) and \(\chi\)
is a smooth cutoff on the patch equal to one on the support of
\(a(-\eta_2/\eta_3)b(\eta_3)\).

To estimate the input and output norms, let \(H\) be homogeneous of
degree one with uniform smooth bounds and
\(|\partial_{\eta_2}^2H|\simeq1\) on the patch. For \(L\ge1\), put
\[
 K_L^H(X)=\frac1{(2\pi)^2}\int_{\R^2}
 e^{i[X\cdot\eta+LH(\eta)]}a(-\eta_2/\eta_3)b(\eta_3)\dd\eta .
\]
Plancherel and van der Corput in \(\eta_2\) give
\(\|K_L^H\|_2\simeq1\) and \(\|K_L^H\|_\infty\lesssim L^{-1/2}\).
As in \eqref{eq:translated-low-linfty}, translation and rescaling give a uniform
\(L^1\) bound for the kernel of each sector of width \(L^{-1/2}\).
Summing gives \(\|K_L^H\|_1\lesssim L^{1/2}\). Hence
\[
 L^{-1/4}\lesssim\frac{\|K_L^H\|_2^{3/2}}{\|K_L^H\|_1^{1/2}}
 \le\|K_L^H\|_4
 \le\|K_L^H\|_2^{1/2}\|K_L^H\|_\infty^{1/2}
 \lesssim L^{-1/4}.
\]

We apply this estimate at the two scales \(2^j\) and \(M\), where
\[
 M=2^j\delta',\qquad
 P(u,\eta)=u q_{d,m}(\eta)+\delta R_k(u,\eta).
\]
On the chosen patch,
\(|\partial_{\eta_2}^2 E_d|\simeq|\partial_{\eta_2}^2 q_{d,m}|\simeq1\).
Since \(u\ge2^{-m}\) and \(R_k\) has uniform smooth bounds,
\(|\partial_{\eta_2}^2P(u,\eta)|\simeq1\) for large \(k\).
By \eqref{eq:cor-explicit} and Fourier inversion with \(\xi'=2^j\eta\),
\[
 \begin{aligned}
 g_{j,k}(x)&=2^{2j}K_{2^j}^{-E_d}(2^jx),\\
 Q_{u^{-1/m},j}^{k,\nu}g_{j,k}(y')&=\psi(u)2^{2j}K_M^{P(u,\cdot)}(2^jy').
 \end{aligned}
\]
Hence
\[
 \frac{\|Q_{u^{-1/m},j}^{k,\nu}g_{j,k}\|_{L^4(\R^2\times J_m)}}
      {\|g_{j,k}\|_{L^4(\R^2)}}
 \simeq\frac{2^{3j/2}M^{-1/4}}{2^{3j/2}(2^j)^{-1/4}}
 =(\delta')^{-1/4}.
\]
If \eqref{eq:cor-intro} held with exponent \(\alpha<1/4\), taking
\(j=mk+1\) would give
\((\delta')^{-(1/4-\alpha-\varepsilon)}\lesssim_\varepsilon 2^\varepsilon\).
For \(0<\varepsilon<1/4-\alpha\), this contradicts \(\delta'\to0\)
as \(k\to\infty\).

\phantomsection

\bigskip
\pdfbookmark[1]{Author addresses}{author-addresses}
\authoraddress{Xudong Nie}
  {Department of Mathematics and Physics, Shijiazhuang Tiedao University,\\
   Shijiazhuang 050043, P.R. China}
  {nxd2016@stdu.edu.cn}
\authoraddress{Dunyan Yan}
  {\ucasaddress}
  {ydunyan@mails.ucas.ac.cn}
\authoraddress{Yaqing Yang}
  {\ucasaddress}
  {yangyaqing23@mails.ucas.ac.cn}

\addcontentsline{toc}{section}{References}
\begingroup
\small
\begin{thebibliography}{99}
\setlength{\itemsep}{4.5pt plus 1pt minus 1pt}
\bibitem{JSW2008}
R.~L. Jones, A. Seeger and J. Wright,
Strong variational and jump inequalities in harmonic analysis,
\href{https://doi.org/10.1090/S0002-9947-08-04538-8}{Trans. Amer. Math. Soc. \textbf{360} (2008), 6711--6742}.

\bibitem{Li2018}
W. Li, Maximal functions associated with nonisotropic dilations of
hypersurfaces in \(\mathbb R^3\),
\href{https://doi.org/10.1016/j.matpur.2018.03.006}{J. Math. Pures Appl. \textbf{113} (2018), 70--140}.

\bibitem{GLMX2023}
C. Gao, B. Liu, C. Miao and Y. Xi, Square function estimates and local
smoothing for Fourier integral operators,
\href{https://doi.org/10.1112/plms.12521}{Proc. Lond. Math. Soc. \textbf{126} (2023), 1923--1960}.

\bibitem{Nie2026}
X. Nie, Sharp variational inequalities for average operators over finite
type curves in the plane,
\href{https://doi.org/10.1016/j.jfa.2026.111394}{J. Funct. Anal. \textbf{290} (2026), 111394}.

\bibitem{Stein1976}
E.~M. Stein, Maximal functions: Spherical means,
Proc. Natl. Acad. Sci. USA \textbf{73} (1976), 2174--2175.

\bibitem{Bourgain1986}
J. Bourgain, Averages in the plane over convex curves and maximal operators,
J. Analyse Math. \textbf{47} (1986), 69--85.

\bibitem{IKM2010}
I.~A. Ikromov, M. Kempe and D. M\"uller,
Estimates for maximal functions associated with hypersurfaces in
\(\mathbb R^3\) and related problems of harmonic analysis,
Acta Math. \textbf{204} (2010), 151--271.

\bibitem{Iosevich1994}
A. Iosevich, Maximal operators associated to families of flat curves in
the plane, Duke Math. J. \textbf{76} (1994), 633--644.

\bibitem{NW2026}
X. Nie and P. Wang, On variational inequalities for averages over
hypersurfaces, \href{https://arxiv.org/abs/2611.01816}{arXiv:2611.01816} (2026).

\bibitem{GWZ2020}
L. Guth, H. Wang and R. Zhang, A sharp square function estimate for the cone
in \(\mathbb R^3\), \href{https://doi.org/10.4007/annals.2020.192.2.6}{Ann. of Math. (2) \textbf{192} (2020), 551--581}.

\bibitem{MSS1993}
G. Mockenhaupt, A. Seeger and C.~D. Sogge, Local smoothing of Fourier
integral operators and Carleson--Sj\"olin estimates,
\href{https://doi.org/10.1090/S0894-0347-1993-1168960-6}{J. Amer. Math. Soc. \textbf{6} (1993), 65--130}.

\bibitem{Kung2006}
D.~T.~S. Kung, Local smoothing for operators failing the cinematic
curvature condition,
\href{https://doi.org/10.1016/j.jmaa.2005.12.007}{J. Math. Anal. Appl. \textbf{324} (2006), 460--471}.

\bibitem{LWZ2022}
W. Li, H. Wang and Y. Zhai,
Sparse domination and \(L^p\to L^q\) estimates for maximal functions
associated with curvature, \href{https://arxiv.org/abs/2202.09944}{arXiv:2202.09944} (2022).

\bibitem{BORSS2022}
D. Beltran, R. Oberlin, L. Roncal, A. Seeger and B. Stovall,
Variation bounds for spherical averages,
\href{https://doi.org/10.1007/s00208-021-02218-2}{Math. Ann. \textbf{382} (2022), 459--512}.

\bibitem{SS1985}
C.~D. Sogge and E.~M. Stein, Averages of functions over hypersurfaces in \(\R^n\),
\href{https://doi.org/10.1007/BF01388869}{Invent. Math. \textbf{82} (1985), 543--556}.

\bibitem{SteinCurves1976}
E.~M. Stein, Maximal functions: Homogeneous curves,
\href{https://doi.org/10.1073/pnas.73.7.2176}{Proc. Natl. Acad. Sci. USA \textbf{73} (1976), 2176--2177}.

\bibitem{Sogge1991}
C.~D. Sogge, Propagation of singularities and maximal functions in the plane,
\href{https://doi.org/10.1007/BF01245080}{Invent. Math. \textbf{104} (1991), 349--376}.

\bibitem{MSS1992}
G. Mockenhaupt, A. Seeger and C.~D. Sogge, Wave front sets, local smoothing
and Bourgain's circular maximal theorem,
\href{https://doi.org/10.2307/2946549}{Ann. of Math. (2) \textbf{136} (1992), 207--218}.
\bibitem{Lepingle1976}
D. L\'epingle, La variation d'ordre \(p\) des semi-martingales,
Z. Wahrscheinlichkeitstheorie verw. Gebiete \textbf{36} (1976), 295--316.

\bibitem{Bourgain1989}
J. Bourgain, Pointwise ergodic theorems for arithmetic sets,
Publ. Math. Inst. Hautes \'Etudes Sci. \textbf{69} (1989), 5--41.
\end{thebibliography}
\endgroup
\end{document}